\documentclass[11pt]{scrartcl}

\usepackage{authblk}
\usepackage{siunitx}
\usepackage{graphicx}
\usepackage[style=apa, maxcitenames=2, mincitenames=1, uniquelist=false]{biblatex}
\usepackage{pdflscape}
\usepackage{booktabs}
\usepackage{tabularx}
\newcolumntype{Y}{>{\centering\arraybackslash}X}
\usepackage{enumitem}
\usepackage[table]{xcolor}
\usepackage{amsmath}
\usepackage{amssymb}
\usepackage{pifont}
\newcommand{\cmark}{\ding{51}}
\newcommand{\xmark}{\ding{56}}
\usepackage{longtable}
\usepackage{array}
\newcolumntype{P}[1]{>{\centering\arraybackslash}p{#1}}
\usepackage{ragged2e}
\usepackage{makecell}
\usepackage{pgfplots}
\pgfplotsset{compat=1.18}
\usetikzlibrary{plotmarks}
\usepgfplotslibrary{statistics}
\definecolor{okorange}{RGB}{230,159,0}
\definecolor{okskyblue}{RGB}{86,180,233}
\definecolor{okgreen}{RGB}{0,158,115}
\definecolor{okyellow}{RGB}{240,228,66}
\definecolor{okblue}{RGB}{0,114,178}
\definecolor{okvermillion}{RGB}{213,94,0}
\definecolor{okpurple}{RGB}{204,121,167}
\definecolor{kwfred}{RGB}{255,0,0}
\definecolor{emclightblue}{RGB}{34,164,207}
\definecolor{emcdarkblue}{RGB}{12,32,116}
\definecolor{colorschemelightblue}{RGB}{166,206,227}
\definecolor{colorschemedarkblue}{RGB}{31,120,180}
\definecolor{colorschemelightgreen}{RGB}{178,223,138}
\definecolor{colorschemedarkgreen}{RGB}{51,160,44}
\definecolor{colorschemelightred}{RGB}{251,154,153}
\definecolor{colorschemedarkred}{RGB}{227,26,28}
\definecolor{colorschemelightorange}{RGB}{253,191,111}
\pgfplotscreateplotcyclelist{plot_cycle_list}{
    {color=okblue,mark=*,thick},
    {color=okorange,mark=square*,thick},
    {color=okgreen,mark=triangle*,thick},
    {color=okvermillion,mark=diamond*,thick},
    {color=okpurple,mark=star,thick}
}
\pgfplotsset{
    /pgfplots/bar cycle list/.style={/pgfplots/cycle list={
            {okblue, fill=okblue, draw=okblue},
            {okorange, fill=okorange, draw=okorange},
            {okgreen, fill=okgreen, draw=okgreen},
            {okvermillion, fill=okvermillion, draw=okvermillion},
            {okpurple, fill=okpurple, draw=okpurple}
        },
    },
}
\pgfplotscreateplotcyclelist{boxplot_cycle_list}{
    {fill=okblue!30, draw=okblue, mark=*},
    {fill=okorange!30, draw=okorange, mark=square*},
    {fill=okgreen!30, draw=okgreen, mark=triangle*},
    {fill=okvermillion!30, draw=okvermillion, mark=diamond*},
    {fill=okpurple!30, draw=okpurple, mark=star}
}
\usepackage{pgfplotstable}
\usepgfplotslibrary{groupplots}
\usepackage{csvsimple}
\usepackage{subcaption}
\newcounter{sp}
\newcommand{\subplotlabel}[3]{%
  \stepcounter{sp}%
  \edef\combinedLabel{fig:#1_\alph{sp}}%
  \node[text width=1em, anchor=north west, fill=white, fill opacity=0.8, text opacity=1, inner sep=3pt] at (rel axis cs: #2,#3)
                {\subcaption{\label{\combinedLabel}}};%
}
\usepackage{adjustbox}
\usepackage{etoolbox}          
\usetikzlibrary{patterns}

\usepackage{cancel} 
\usepackage{geometry} 
\usepackage{afterpage}
\usepackage{setspace}
\usepackage{flafter}   

\usepackage{algorithm}
\usepackage{algpseudocode}
\newcommand{\AlgLabel}[1]{%
  \leavevmode\phantomsection
  \addtocounter{ALG@line}{-1}
  \refstepcounter{ALG@line}%
  \label{#1}%
}
\algrenewcommand{\algorithmicrequire}{\textbf{Input:}}
\algrenewcommand{\algorithmicensure}{\textbf{Output:}}
\algnewcommand\algorithmicforeach{\textbf{for each}}
\algdef{S}[FOR]{ForEach}[1]{\algorithmicforeach\ #1\ \algorithmicdo}

\usepackage{anysize} 
\marginsize{3cm}{3cm}{3cm}{3cm}

\usepackage[hidelinks]{hyperref}
\usepackage[nameinlink,noabbrev,capitalise]{cleveref}
\makeatletter
\AddToHook{cmd/appendix/before}{\def\cref@section@alias{appendix}}
\makeatother
\crefname{ALG@line}{line}{lines}
\Crefname{ALG@line}{Line}{Lines}

\newcommand{\patients}{\mathcal{P}}

\newcommand{\projects}{\mathcal{Q}}
\newcommand{\possibleWaitingProjects}{\mathcal{Q}^{\mathrm{wait}}}
\newcommand{\resources}{\mathcal{R}}
\newcommand{\resourceJobs}{\mathcal{J}_r}
\newcommand{\outpatientClinicians}{\mathcal{O}}
\newcommand{\blocks}{\mathcal{FB}}
\newcommand{\bedblocks}{\mathcal{BB}}
\newcommand{\chairblocks}{\mathcal{CB}}
\newcommand{\jobs}{\mathcal{J}}
\newcommand{\outpatientClinicJobs}{\jobs^{\mathrm{OC}}}
\newcommand{\dayTreatmentCenterJobs}{\jobs^{\mathrm{DTC}}}
\newcommand{\physicalJobs}{\jobs^{\mathrm{physical}}}
\newcommand{\timeSlots}{\mathcal{T}}
\newcommand{\timeSlotsOnDay}{\mathcal{T}_d}
\newcommand{\days}{\mathcal{D}}
\newcommand{\treatmentPlaces}{\mathcal{F}}

\newcommand{\beds}{\mathcal{B}}
\newcommand{\precedenceRelations}{\mathcal{PREC}}
\newcommand{\maxInterjobDays}{\mathcal{M}ax{\mathcal{ID}}}
\newcommand{\minInterjobDays}{\mathcal{M}in{\mathcal{ID}}}

\newcommand{\objective}{\mathrm{Obj}}
\newcommand{\bigMdays}{M^{\mathrm{days}}}
\newcommand{\bigMtime}{M^{\mathrm{time}}}
\newcommand{\schedule}{\mathcal{S}}
\newcommand{\model}{\mathcal{M}}
\title{\large General model and batch scheduling approach for inter- and intraday scheduling of outpatient chemotherapy appointments}

\author[a,$\ast$]{\normalsize J.C.A. Faasse}
\author[a]{\normalsize J.T. van Essen}
\author[b,c]{\normalsize U.J. Corredoira}
\author[b]{\normalsize P. Veenstra}
\author[b]{\normalsize M. Mulder}
\author[c]{\normalsize S.F. Petit}
\affil[a]{\normalsize Delft Institute of Applied Mathematics, Delft University of Technology, Mekelweg 4, 2628 CD, Delft, The Netherlands}
\affil[b]{\normalsize Department of Medical Oncology, Erasmus MC Cancer Institute, University Medical Center Rotterdam, The Netherlands, P.O. Box 2040, 3000 CA, Rotterdam, The Netherlands}
\affil[c]{\normalsize Department of Radiotherapy, Erasmus MC Cancer Institute, University Medical Center Rotterdam, The Netherlands,  P.O. Box 2040, 3000 CA, Rotterdam, The Netherlands}
\date{\normalsize \today}

\begin{document}

\maketitle
\footnotetext{*Corresponding author (email address: j.c.a.faasse@tudelft.nl).}
\begin{abstract}
\noindent Cancer care is facing major challenges, due to high expected increases in cancer incidence and personnel shortages. To maintain a high quality of care, automated scheduling procedures could improve resource utilization and reduce the scheduling workload. In this work, we focus on scheduling outpatient systemic therapy appointments (including chemotherapy) and provide a general model that includes all steps of blood collection, blood analysis, consultation, drug preparation, and infusion, while allowing for heterogeneous patient pathways and multiple treatment cycles per patient. The scheduling problem is formulated as a deterministic Mixed-Integer Linear Program for inter- and intraday multi-appointment scheduling and resource assignments, which is solved using a commercial solver. A batch scheduling approach is developed to study the effect of the number of patients that is scheduled simultaneously, reflecting different options for integration in clinical workflows. A case study is performed based on the systemic therapy outpatient clinic of a Dutch Academic Medical Center. Results from computational experiments indicate that good schedules can be obtained with respect to all included objectives on efficiency, patients' time spent in the hospital and staff workload, and that scheduling larger batches of patients simultaneously leads to schedules of higher quality.

\vskip\baselineskip\noindent \textbf{Keywords: } OR in health services, chemotherapy (systemic therapy), multi-appointment scheduling, mixed-integer linear programming, batch scheduling. 
\end{abstract}
\section{Introduction}\label{sec:introduction}

Cancer is globally a major cause of death (one in five deaths in 2023) \parencite{oecd_health_2025}. As cancer incidence is projected to increase with 67\% worldwide from 2024 to 2050 \parencite{sung_global_2026}, while the world population is projected to grow by 19\%
in the same period \parencite{united_nations_world_2024}, cancer care is facing major challenges. The additional increase of the proportion of the population aged 65 or older from 18.5\% in 2023 to 26.4\% in 2050 \parencite{oecd_health_2025}, results in an even smaller working age population for a much larger group of cancer patients. Because of these developments, large healthcare personnel shortages can be expected. These shortages can lead to treatment delay, which is associated with increased mortality across all common forms of cancer treatment \parencite{hanna_mortality_2020}, indicating both the effectiveness of treatments and the importance of efficient scheduling processes. Therefore, we develop an automated scheduling procedure to increase efficiency of resource utilization, patient satisfaction and scheduling workload reduction.

In this work, we focus on systemic therapy administered intravenously, i.e. cancer treatments such as chemotherapy, immunotherapy or antibody-drug conjugates. Intravenous systemic therapy treatment protocols can consist of multiple drug infusions that are administered over a period of time that can range from a week to several months, where strict adherence to the determined time intervals between infusions is important to obtain the best clinical outcome. Systemic therapy treatments are usually given at a day treatment center (DTC) in an outpatient setting, meaning that patients only come to the hospital for the infusion itself and do not stay overnight. In many cases, a patient requires a consultation with the treating oncologist, hematologist or nurse practitioner in an outpatient clinic (OC) before treatment, to check if the patient is fit enough to receive the treatment, based on blood levels, treatment-related symptoms and physical fitness. Scheduling these connected appointments for all patients is already a complex and time-demanding task, and becomes even more so with the expected increases in cancer incidence and healthcare personnel shortages. Scheduling outpatient oncological care today is often done manually, and while many studies show the potential of automated scheduling methods to improve the quality of patient appointment schedules and the time required to create them, their implementation rate remains very low \parencite{lame_outpatient_2016,marynissen_literature_2019,hadid_operations_2022}.

Most studies on outpatient appointment scheduling methods only consider part of the problem, e.g. assigning start times to appointments assuming the appointment day is already determined, or scheduling infusions without considering preceding consultations or blood draws \parencite{lame_outpatient_2016,hadid_operations_2022,bazrafshan_outpatient_2025}. Note that considering such interdependent parts separately generally yields suboptimal results. Recently, \textcite{carello_interday_2026} concluded that they were the first to consider both determining the appointment day (interday scheduling) and assigning a start time (intraday scheduling) in a setting where both infusions and preceding consultations are taken into account. However, they do so under multiple assumptions that we argue do not hold in general, e.g. that blood collection, blood analysis, and the time required to prepare an infusion do not have to be taken into account during scheduling and that a consultation and following treatment are always scheduled on the same day. 

\begin{figure}[h] 
    \centering
    \includegraphics[width=\linewidth]{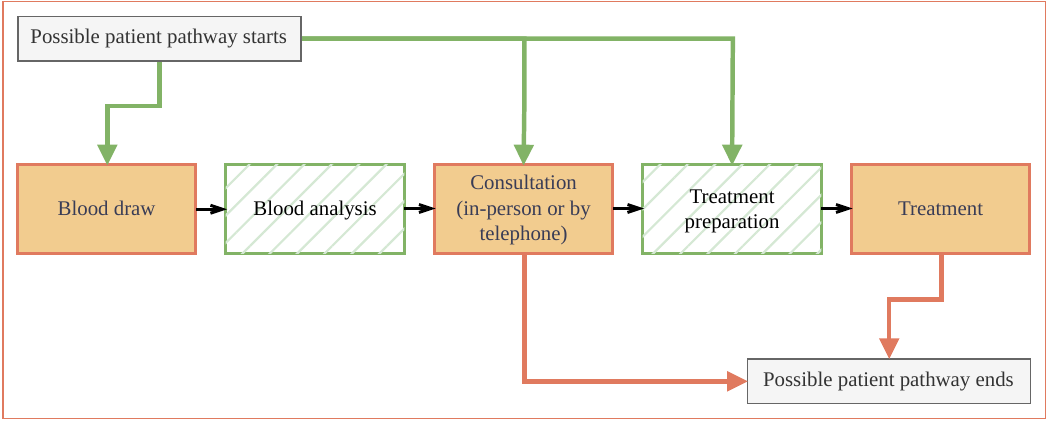}
    \caption{Flowchart of the most common patient pathways at the outpatient oncology clinic. The solid steps require the patients' involvement, whereas patients are not involved in the hatched steps.}
    \label{fig:MedOncFlowChart}
\end{figure}

In this study, we develop a model for the inter- and intraday scheduling process of an outpatient oncology clinic, capturing the complete patient pathway of blood collection, consultation, and treatment, as well as the required steps in between, namely blood analysis and treatment preparation. By considering these interconnected activities within a single model, we aim to improve scheduling outcomes compared to treating parts of the patient pathway separately. Since not all patients require the complete pathway, we allow for pathway heterogeneity, meaning that each patient can require a subset of tasks and appointments from the complete pathway. The most common patient pathways are illustrated in \cref{fig:MedOncFlowChart}. Note that we consider the patient \emph{journey} to consist of all appointments a patient requires during the period of treatment that can span multiple weeks, months or years, whereas we define a patient \emph{pathway} as a set of one or more connected appointments spread over at most two days. Thus, the complete patient \emph{journey} can consist of many subsequent \emph{pathways}. The model is general in the sense that additional appointment or task types can be added without fundamentally reformulating the model, making it also applicable to multi-appointment scheduling problems in other contexts.

We consider three main aspects to assess the quality of appointment schedules within the model, namely 1) the number of hospital visits for the complete patient pathway, 2) patient waiting time in the hospital between appointments, and 3) the workload balance at the day treatment center.
Patients who require both a treatment at a day treatment center and a preceding consultation at an outpatient clinic often have to come to the hospital on two subsequent days: one for the consultation (and possibly blood draw before that), and the next for the treatment. In some cases, this is either a deliberate scheduling decision (e.g. by \textcite{alvarado_chemotherapy_2018,dobish_next-day_2003}), or assumed to be the standard way of working (e.g. by \textcite{demir_stochastic_2021}). However, patients generally prefer to have all appointments on the same day \parencite{lau_patients_2014}. Therefore, the main objective is to schedule all appointments of one patient pathway on one weekday for as many patients as possible. An additional motivation for this objective is that a reduction in patient travel movements could also result in increased sustainability of the treatment processes.
Second, waiting in the hospital between different appointments on the same day is demanding for patients and a source of dissatisfaction \parencite{lis_distribution_2009}. Therefore, the waiting time of patients between different appointments on the same day should be minimized.
Third, nurses at a day treatment center may experience imbalances of their workload throughout the week and throughout the working day. Some weekdays are generally busier than others, and the variability in workload on a given weekday can also be large. A balanced and predictable workload division is desired.

We model the problem as an extended Resource-Constrained Multi-Project Scheduling Problem (RCMPSP), and formulate it as a deterministic Mixed-Integer Linear Program (MILP) that includes all required constraints and desired objectives. We develop a solution approach for this problem, with the possibility to modify the relative importance of the objectives. 
To determine the prioritization of objectives that leads to the most desirable outcomes for the clinic, it is important to know how the objectives affect the generated schedules. Therefore, we conduct computational experiments to test the performance of the solution approach for different combinations of objectives. 

A priori, it is not obvious how the developed scheduling method can best be integrated in the scheduling workflow of planning personnel. One important aspect of this is the frequency with which the scheduling method is used. This could vary for example between once for every newly ordered appointment and once at the end of every day to schedule all newly ordered appointments gathered that day. Note that this is a decision at the strategic level, that affects the operational decision-making. The solution method allows for scheduling ordered appointments all at once or in batches of variable size, leaving previously scheduled appointments unaltered, similar to the approach used by \textcite{hooshangi-tabrizi_improving_2020}. Note that fixing previously scheduled appointments leads to less flexibility for scheduling newly ordered appointments. Therefore, smaller batch sizes can generally be expected to result in reduced schedule quality, as \textcite{hooshangi-tabrizi_improving_2020} observed in their setting. However, large batch sizes might be difficult to work with in practice. To study the effect of different workflows on the quality of generated schedules, experiments are executed with different sizes of batches of appointments that are scheduled simultaneously.
Computational experiments are performed based on historical appointment data from the Department of Medical Oncology of the Erasmus MC Cancer Institute (EMC) in Rotterdam, The Netherlands.

To conclude, the main contributions of this study are:
\begin{itemize}
    \item A general deterministic model for combined interday and intraday outpatient systemic therapy scheduling that captures complete and heterogeneous patient pathways, allowing multiple treatment cycles per patient;
    \item A model in which the number of patients with consultations and treatments on the same day can be optimized at the operational level;
    \item Application of a batch scheduling approach to evaluate different workflow integration possibilities.
\end{itemize}

The remaining sections are ordered as follows. Relevant literature on outpatient chemo-therapy scheduling is reviewed in \cref{sec:literature_review}. The MILP model is formulated in \cref{sec:MILP}. The developed solution method is explained in \cref{sec:methods}. Results of computational experiments are discussed in \cref{sec:results}. We end the paper with concluding remarks in \cref{sec:conclusion}.

\section{Literature review}\label{sec:literature_review}
The scheduling problem we consider can be classified as a resource-constrained (multi-)project scheduling problem (RC(M)PSP), which is widely studied in different variants and with various extensions (see reviews by \textcite{aghileh_multi-project_2024,sanchez_resource-constrained_2023,artigues_fifty_2026,pellerin_survey_2020,ding_extensions_2023}). The setting we consider is also closely related to multi-appointment scheduling in healthcare (see reviews by \textcite{marynissen_literature_2019,leeftink_multi-disciplinary_2020}). Different hospital departments with different types of appointments, resources etc. result in a wide variety of scheduling problems. Studies focusing specifically on outpatient chemotherapy scheduling are reviewed by \textcite{lame_outpatient_2016,hadid_operations_2022,bazrafshan_outpatient_2025}. Note that while most studies specifically address chemotherapy, this is mostly representative for systemic intravenous therapy in general. These scheduling problems are often special cases of the RC(M)PSP. However, considered objectives and additional constraints are not always typical for the RC(M)PSP, e.g. a planning horizon divided into separate parts (i.e. days), patient waiting time (not necessarily equal to project makespan), or workload balancing. Not all of these outpatient chemotherapy scheduling problems are modeled as multi-appointment or multi-project problems. For example, \textcite{alvarado_chemotherapy_2018} consider a scheduling problem for only one patient at a time, and some studies consider only a single treatment appointment per patient \parencite{demir_stochastic_2021,gul_nursing_2024,karakaya_stochastic_2023,santibanez_operations_2012}. 

In the following, we discuss selected studies in more detail. Note that we only include studies that focus on solving outpatient chemotherapy scheduling problems at the operational level and omit studies at the strategic or tactical level or in a different context. \cref{tab:outpatient_chemotherapy_literature} summarizes which aspects of the outpatient chemotherapy scheduling problem are considered in the selected studies. We elaborate on this in the following sections.
\afterpage{%
\newgeometry{bottom=2.5cm, left=2cm}
\begin{landscape}
\begin{table}
    \centering
    \caption{Overview of related outpatient chemotherapy scheduling literature.}
    \label{tab:outpatient_chemotherapy_literature}
    \makebox[1\textwidth][c]{%
    \begin{tabularx}{242mm}{l|YYYYYYYY|w{c}{0.9cm}w{c}{0.9cm}|c|w{c}{0.9cm}w{c}{0.9cm}|w{c}{0.9cm}w{c}{0.9cm}|w{c}{0.5cm}w{c}{0.5cm}w{c}{0.5cm}}
    \toprule
         & \multicolumn{8}{p{4.9cm}|}{\makecell[c]{Scope}} & \multicolumn{2}{p{2.4cm}|}{\makecell[c]{Blood\\collection}} & \multicolumn{1}{p{1.5cm}|}{\makecell[c]{Blood\\analysis}} & \multicolumn{2}{p{2.4cm}|}{\makecell[c]{Consultation}} & \multicolumn{2}{p{2.4cm}|}{\makecell[c]{Drug\\preparation}}& \multicolumn{3}{p{2.4cm}}{\makecell[c]{Infusion}}\\
         \cmidrule{2-19}
         &  \multicolumn{8}{p{4.9cm}|}{\begin{enumerate}[nosep,leftmargin=*]
             \item Interday scheduling
             \item Intraday scheduling
             \item Sequential scheduling
             \item Same-day scheduling
             \item Next-day scheduling
             \item Multiple treatment cycles
             \item Pathway heterogeneity
             \item Uncertainty
         \end{enumerate}} & \multicolumn{2}{p{2.4cm}|}{\begin{enumerate}[nosep,leftmargin=*]
             \item Considered
             \item Resource \newline assignment
         \end{enumerate}}   & \multicolumn{1}{p{1.5cm}|}{} & \multicolumn{2}{p{2.4cm}|}{\begin{enumerate}[nosep,leftmargin=*]
             \item Considered
             \item Resource \newline assignment
         \end{enumerate}} &\multicolumn{2}{p{2.4cm}|}{\begin{enumerate}[nosep,leftmargin=*]
             \item Considered
             \item Resource \newline assignment
         \end{enumerate}}& \multicolumn{3}{p{2.4cm}}{\begin{enumerate}[nosep,leftmargin=*]
             \item Considered
             \item Chair/bed \newline assignment
             \item Nurse \newline assignment
         \end{enumerate}}\\
         \cmidrule{2-19}
        Paper                                     & 1 & 2 & 3 & 4 & 5 & 6 & 7 & 8 & 1 & 2 &   & 1 & 2 & 1 & 2 & 1 & 2 & 3 \\
        \midrule
        \cite{alvarado_chemotherapy_2018}           & x & x &   &   & x & x &   & x &   &   &   &   &   &   &   & x & x & x \\
         \arrayrulecolor{lightgray}\hline
        \cite{benzaid_chemotherapy_2020}            & x & x &   &   & x & x &   & x &   &   &   &   &   &   &   & x &   & x \\
         \hline
        \cite{bouras_three-stage_2017}              &   & x &   & x &   &   &   &   &   &   &   & x & x & x & x & x & x & x \\
         \hline
        \cite{carello_interday_2026}                & x & x &   & x &   &   &   &   &   &   &   & x &   &   &   & x & x &   \\
         \hline
        \cite{cataldo_multistage_2023}              & x & x & x &   & x & x &   &   &   &   &   &   &   &   &   & x & x & x \\
         \hline
        \cite{corsini_hybrid_2022}                  &   & x &   & x &   &   &   & x &   &   &   & x &   & x &   & x &   &   \\
         \hline
        \cite{demir_stochastic_2021}                &   & x &   &   & x &   &   & x &   &   &   &   &   &   &   & x & x & x \\
         \hline
        \cite{garaix_daily_2020}                    &   & x &   & x &   &   &   & x &   &   &   & x &   & x &   & x &   &   \\
        \hline
        \cite{gul_nursing_2024}                     &   & x &   &   & x &   &   & x &   &   &   &   &   &   &   & x & x & x \\
        \hline
        \cite{hadid_clustering_2022}                & x & x &   &   &   &   &   & x & x &   & x & x &   & x &   & x &   &   \\
        \hline
        \cite{han_multi-appointment_2024}           &   & x &   & x &   &   & x & x & x & x & x & x & x &   &   & x &   & x \\
        \hline
        \cite{heshmat_solving_2021}                 & x & x & x &   &   &   &   & x & x &   & x & x &   & x &   & x &   &   \\
        \hline
        \cite{hooshangi-tabrizi_improving_2020}     & x & x &   &   & x & x &   &   &   &   &   &   &   &   &   & x & x &   \\
        \hline
        \cite{issabakhsh_scheduling_2021}           & x & x &   & x &   & x & x &   &   &   &   & x &   &   &   & x & x &   \\
        \hline
        \cite{karakaya_stochastic_2023}             &   & x &   &   & x &   &   & x &   &   &   &   &   &   &   & x &   & x \\
        \hline
        \cite{lyon_column_2023}                     &   & x &   &   &   &   &   &   &   &   &   &   &   & x &   & x &   &   \\
        \hline
        \cite{ozyuksel_coordinating_2025}           &   & x &   & x &   &   &   & x &   &   &   & x &   & x &   & x & x & x \\
        \hline
        \cite{ramos_appointment_2020}               & x & x & x &   & x & x &   &   &   &   &   &   &   & x &   & x & x &   \\
        \hline
        \cite{santibanez_operations_2012}           &   & x &   & x &   &   &   &   &   &   &   & x &   &   &   & x &   & x \\
        \hline
        \cite{tran_outpatient_2022}                 & x & x &   & x &   & x & x &   &   &   &   & x &   & x &   & x &   &   \\
        \hline
        \cite{turkcan_chemotherapy_2012}            & x & x & x &   & x & x &   &   &   &   &   &   &   &   &   & x & x & x \\
        \hline\arrayrulecolor{black}
        This work                                   & x & x &   & x & x & x & x &   & x &   & x & x & x & x &   & x & x &  \\
    \bottomrule
    \end{tabularx}
    }
\end{table}
\end{landscape}
\restoregeometry
}

\subsection{Scope}
First, we discuss the general scope of the scheduling problems in the different studies. Many of the selected studies consider the intraday scheduling problem, and ignore the interday scheduling problem (see \cref{tab:outpatient_chemotherapy_literature}). Among studies that consider both inter- and intraday scheduling, some consider this in a sequential way, where first the interday problem is solved, which is then input for the intraday problem \parencite{cataldo_multistage_2023,heshmat_solving_2021,ramos_appointment_2020,turkcan_chemotherapy_2012}. The other studies consider both simultaneously.

Among studies that consider multiple pathway elements, most assume that all patients follow the same pathway \parencite{bouras_three-stage_2017,carello_interday_2026,corsini_hybrid_2022,garaix_daily_2020,lyon_column_2023,ramos_appointment_2020,ozyuksel_coordinating_2025}. \Textcite{han_multi-appointment_2024} explicitly allow for different combinations of consultation, blood test and treatment appointments. \Textcite{tran_outpatient_2022} generate test instances with consultation durations of zero for some patients, to simulate not requiring consultation. In the work of \textcite{issabakhsh_scheduling_2021}, patients may or may not have a consultation before treatment. \Textcite{santibanez_operations_2012} do not make explicit whether all patients have a consultation before treatment or only some patients. \Textcite{hadid_clustering_2022,heshmat_solving_2021} do not specify if they allow for pathway heterogeneity in their simulation frameworks.

With respect to the relation between consultations and treatments, some studies assume a same-day scheduling policy \parencite{bouras_three-stage_2017,corsini_hybrid_2022,garaix_daily_2020,han_multi-appointment_2024,ozyuksel_coordinating_2025,carello_interday_2026,tran_outpatient_2022,issabakhsh_scheduling_2021,santibanez_operations_2012}. Others assume a next-day scheduling policy, either explicitly \parencite{demir_stochastic_2021,benzaid_chemotherapy_2020,hooshangi-tabrizi_improving_2020} or implicitly by not including consultations in the problem in any way \parencite{gul_nursing_2024,karakaya_stochastic_2023,alvarado_chemotherapy_2018,cataldo_multistage_2023,ramos_appointment_2020,turkcan_chemotherapy_2012}. \textcite{lyon_column_2023} assume that a physician is always available to evaluate a patient immediately before treatment, without need for a separate appointment. \textcite{santibanez_operations_2012} require that a same-day consultation is already scheduled, to be able to take it into account when scheduling a subsequent treatment. \textcite{issabakhsh_scheduling_2021} take same-day consultation appointments into account in precedence constraints and a waiting time objective, considering them as already scheduled. \Textcite{hadid_clustering_2022,heshmat_solving_2021} do not specify what policy they use in their simulation frameworks. Note that none of the selected studies that schedule both consultations and treatments consider the choice between same-day and next-day scheduling at the operational level.

Among studies that consider both inter- and intraday scheduling, most consider a multi-appointment problem. However, in most of these studies, either multiple treatment cycles per patient are scheduled, but only considering the infusion \parencite{alvarado_chemotherapy_2018,benzaid_chemotherapy_2020,cataldo_multistage_2023,hooshangi-tabrizi_improving_2020,turkcan_chemotherapy_2012}, or multiple pathway components are scheduled, but only for at most one cycle per patient \parencite{carello_interday_2026}. \Textcite{issabakhsh_scheduling_2021,tran_outpatient_2022,ramos_appointment_2020} do consider both multiple multiple treatment cycles per patient and multiple pathway elements. \Textcite{hadid_clustering_2022,heshmat_solving_2021} include several components into a simulation-optimization framework, but only explicitly schedule infusions.

Several studies consider uncertainty in some way within the scheduling problem. Uncertainty in appointment or task duration is most frequently studied \parencite{alvarado_chemotherapy_2018,corsini_hybrid_2022,demir_stochastic_2021,gul_nursing_2024,hadid_clustering_2022,han_multi-appointment_2024,heshmat_solving_2021,karakaya_stochastic_2023,ozyuksel_coordinating_2025}. Furthermore, some studies consider uncertainty in cancellations, no-shows or deferrals \parencite{benzaid_chemotherapy_2020,han_multi-appointment_2024,garaix_daily_2020,ozyuksel_coordinating_2025}. \Textcite{alvarado_chemotherapy_2018} include uncertainty in treatment acuity, while \Textcite{alvarado_chemotherapy_2018,benzaid_chemotherapy_2020} include uncertainty in nurse availability. Several studies use a scenario-based stochastic optimization approach to incorporate uncertainty \parencite{alvarado_chemotherapy_2018,demir_stochastic_2021,karakaya_stochastic_2023,gul_nursing_2024,ozyuksel_coordinating_2025}. \Textcite{garaix_daily_2020} generate instances with random deferrals, which they solve using a deterministic method. \Textcite{corsini_hybrid_2022} evaluate solutions based on multiple scenarios within their metaheuristic. \Textcite{benzaid_chemotherapy_2020} simulate cancellations and nurse absences to evaluate their daily patient-nurse assignment method. Others use a simulation framework to evaluate solutions within their optimization methods \parencite{hadid_clustering_2022,heshmat_solving_2021}. \Textcite{han_multi-appointment_2024} use machine learning methods to make estimates of uncertain parameters, which are inserted in a deterministic optimization problem.

\subsection{Considered pathway elements}
All selected studies schedule infusions, as these are the main appointments in chemotherapy treatments. Around half of the selected studies consider consultations. Some explicitly schedule their start times \parencite{bouras_three-stage_2017,carello_interday_2026,corsini_hybrid_2022,garaix_daily_2020,han_multi-appointment_2024,ozyuksel_coordinating_2025,tran_outpatient_2022}, others consider already scheduled consultation appointments in constraints for scheduling infusions \parencite{issabakhsh_scheduling_2021,santibanez_operations_2012}. About half of the selected studies consider drug preparation. Some explicitly schedule its start time \parencite{bouras_three-stage_2017,garaix_daily_2020,lyon_column_2023,ramos_appointment_2020,tran_outpatient_2022,corsini_hybrid_2022}, others consider it as a minimal lag time before treatment \parencite{ozyuksel_coordinating_2025}. Blood collection and analysis are considered in few studies. \Textcite{han_multi-appointment_2024} explicitly schedule laboratory test appointments. \Textcite{hadid_clustering_2022,heshmat_solving_2021} do not specify how they consider consultations, drug preparation or blood tests in their simulation frameworks.

\subsection{Resource assignment}
Regarding resource assignments, assignments of infusion resources, i.e. chairs/beds and nurses are most common. Some studies consider both, most consider at least one of the two, few consider neither.  Most studies that schedule consultations do not explicitly assign patients to clinicians, often assuming that either such an assignment was already made \parencite{corsini_hybrid_2022,ozyuksel_coordinating_2025,garaix_daily_2020}, or clinicians are pooled and exchangeable \parencite{carello_interday_2026,tran_outpatient_2022}. \Textcite{bouras_three-stage_2017,han_multi-appointment_2024} do assign consultations to individual clinicians. \Textcite{issabakhsh_scheduling_2021,santibanez_operations_2012} do not schedule consultations, but only take existing consultations into account, and therefore, do not assign patients to clinicians. \Textcite{bouras_three-stage_2017} is the only work where drug preparation tasks are assigned to individual pharmacists and \Textcite{han_multi-appointment_2024} is the only work in which laboratory test appointments are assigned to individual resources. \Textcite{hadid_clustering_2022} do not consider any resource assignments, and \textcite{heshmat_solving_2021} do not specify if they consider resource assignments in their simulation frameworks.

\subsection{Positioning our work}
Since a next-day policy is undesirable \parencite{lau_patients_2014}, but a same-day policy might not be feasible for all patients, we argue that scheduling consultations and treatments should be done simultaneously at the interday scheduling level, to be able to apply the same-day policy for as many patients as possible. Because the feasibility of an interday schedule in this multi-appointment setting is highly dependent on intraday time-related constraints, we consider the inter- and intraday scheduling problems simultaneously. Additionally, we take the essential steps of blood collection, blood analysis and drug preparation into account. We choose to schedule these steps explicitly to keep the mathematical model as general as possible, without requiring separate, specific constraints for each of these steps. Additionally, limited capacities of corresponding resources can be easily implemented this way. We argue that the addition of patient pathway heterogeneity is a relevant generalization of the model, because it reflects real-world heterogeneity and provides more flexibility for users of a scheduling tool based on this model. Because strict adherence to intervals between consecutive infusions is an important element of scheduling systemic therapy treatments, we allow for multiple treatment cycles per patient.

Regarding resource assignments for infusions, we consider explicit chair/bed assignment only. However, we consider nurse assignments somewhat implicitly, as they are assumed to be assigned to groups of chairs/beds for which we limit the number of treatment starts and aim to balance the workload. Although, in practice, it might often be known beforehand to which clinician a consultation must be assigned, this might not be the case in general. Therefore, we explicitly assign consultations to clinicians, where each consultation has a set of allowed clinicians (which will often be a singleton, in practice). Because blood collection, blood analysis and drug preparation are typically done outside of the outpatient clinic, we do not consider explicit assignments to corresponding individual resources. However, this could be modeled very similarly to the other resource assignments. In this work, we focus on providing a general, comprehensive model, and leave studying the effect of uncertainty for future research.

To the best of our knowledge, we are the first to study a combined inter- and intraday outpatient systemic therapy scheduling problem, where all steps from blood collection to infusion are explicitly scheduled, with multiple resource assignments, heterogeneous patient pathways and multiple treatment cycles per patient, and that allows for a combination of the same-day and next-day policies with respect to consultations and treatments.

\section{Problem formulation} \label{sec:MILP}
We model the scheduling problem as an extended Resource-Constrained Multi-Project Scheduling Problem (RCMPSP). Patient pathways can be seen as projects within the RCMPSP, and tasks and appointments within the patient pathways as jobs. Different task and appointment types are translated to different job types, each with different processing times and resource requirements. The different resources, e.g. phlebotomists, consultation clinicians, pharmacist assistants, treatment chairs and beds, have different time-dependent capacities, based on availabilities and opening hours. Tasks and appointments within the patient pathways have to follow a fixed order. Therefore, within each project, full precedence is imposed on the jobs within that project. The objectives of maximizing the number of patient pathways scheduled on one day and minimizing patient waiting times are somewhat similar to minimizing the sum of individual project makespans. Specifications for tasks and appointments on which days and times are allowed for scheduling are similar to job release and due dates.

We formulate the RCMPSP model as a Mixed-Integer Linear Program (MILP). The planning horizon is defined by a set of days $\days$. Time is discretized into a set of time slots $\timeSlotsOnDay$ for each day $d \in \days$. All tasks and appointments that have to be scheduled are given in a set of jobs $\jobs$. The main binary decision variables $x_{jdt}$ determine for each job $j \in \jobs$, day $d \in \days$, and time slot $t \in \timeSlotsOnDay$ if job $j$ is scheduled on day $d$ at time slot $t$:
\begin{equation}
        x_{jdt} = \begin{cases}
            1, & \quad \text{if job } j \text{ starts on day } d \text{ at time } t, \\
            0, & \quad \text{otherwise,} \\
        \end{cases} \quad \forall j \in \jobs, d \in \days, t \in \timeSlotsOnDay.
\end{equation}

Because resource capacities are limited, and we do not want the MILP to become infeasible if a subset of jobs cannot be scheduled, we allow jobs to not be scheduled. To prevent cases where only part of a patient pathway is scheduled, e.g. blood draw and laboratory but no consultation, or consultation and pharmacy, but no treatment, we enforce that either all jobs of a patient pathway are scheduled, or none. The set of patient pathways is denoted by $\projects$. Note that a single patient can require multiple pathways $q \in \projects$, e.g. one pathway with blood draw, laboratory and consultation, and a week later another pathway with consultation, pharmacy and treatment. The set of jobs that form patient pathway $q \in \projects$ is denoted by $\jobs_q$, and the patient pathway that contains job $j \in \jobs$ is denoted by $q_j$. We introduce an auxiliary binary variable $z_q$ for each patient pathway $q \in \projects$, indicating if all jobs $j \in \jobs_q$ are scheduled on any day at any time, as follows:
\begin{align}
        &z_q = \begin{cases}
            1, & \quad \text{if all jobs } j \in \jobs_q \text{ are scheduled on any day and time,} \\
            0, & \quad \text{otherwise,}
        \end{cases} &\quad \forall q \in \projects, \\
        & \sum_{d \in \days} \sum_{t \in \timeSlotsOnDay} x_{jdt} = z_{q_j}, &\quad \forall j \in \jobs. \label{eq:link_x_z}
\end{align}
Thus, Constraints \eqref{eq:link_x_z} imply that for each job $j \in \jobs$, we can have $x_{jdt}=1$ for at most one combination of day $d \in D$ and time slot $t \in \timeSlotsOnDay$, and that for each patient pathway $q \in \projects$, we have $z_q=1$ if and only if there is exactly one such combination for each job in $\jobs_q$.

For each job $j \in \jobs$, we introduce auxiliary integer variables $\delta_j$ and $\tau_j$, indicating the day index and start time in time slots of job $j$. Their values are determined by the binary decision variables $x_{jdt}$, as shown in Constraints \eqref{eq:x_delta_link} and \eqref{eq:x_tau_link}. Note that both $\delta_j$ and $\tau_j$ will be equal to zero for jobs $j \in \jobs$ that are not scheduled.
\begin{align}
    & \sum_{d \in \days} \sum_{t \in \timeSlotsOnDay} x_{jdt} d = \delta_j, && \quad \forall j \in \jobs, \label{eq:x_delta_link} \\
    & \sum_{d \in \days} \sum_{t \in \timeSlotsOnDay} x_{jdt} t = \tau_j, && \quad \forall j \in \jobs. \label{eq:x_tau_link}
\end{align}

Upper and lower bounds for the day and start time of the jobs $j \in \jobs$, $d^+_j$ $d^-_j$, $t^+_j$ and $t^-_j$, are enforced in Constraints \eqref{eq:delta_upper_and_lower_bound}-\eqref{eq:tau_upper_and_lower_bound}. We introduce large constants $\bigMdays=\max_{d \in \days} d-\min_{d \in \days} d$ and $\bigMtime=\max_{d \in \days}(\max_{t \in \timeSlots_d}t - \min_{t \in \timeSlots_d}t)$, representing the length of the planning horizon in days, and the length of the longest working day in time slots, respectively. Note that by using $\bigMdays$ and $\bigMtime$, the bounds are only enforced for jobs that are scheduled, i.e. for which $z_{q_j}=1$.
\begin{align}
    & d_j^- - \bigMdays(1-z_{q_j}) \leq \delta_j \leq d_j^+ + \bigMdays(1-z_{q_j}), && \quad \forall j \in \jobs, \label{eq:delta_upper_and_lower_bound} \\
    & t_j^- - \bigMtime(1-z_{q_j}) \leq \tau_j \leq t_j^+ + \bigMtime(1-z_{q_j}), && \quad \forall j \in \jobs. \label{eq:tau_upper_and_lower_bound}
\end{align}
Precedence between different jobs is enforced by Constraints \eqref{eq:precedence_days} and \eqref{eq:precedence_start_times}, where $\precedenceRelations$ is the set of precedence relations $\{i,j\}$, such that job $i \in \jobs$ with duration $s_i$ must be finished before job $j \in \jobs$ can start. The unit of duration $s_i$ is the number of required time slots. In this case, the scheduled day for job $i$, $\delta_i$, cannot be later than the scheduled day for job $j$, $\delta_j$, independent of both start times, as formulated in Constraints \eqref{eq:precedence_days}. Concerning the start times of jobs $i$ and $j$, we require that the end time of job $i$, i.e. the start time $\tau_i$ plus the job duration $s_i$, cannot be later than the start time of job $j$, $\tau_j$, but only if both jobs are scheduled on the same day, i.e., if $\delta_i$ equals $\delta_j$. Note that these relations are only enforced if both corresponding jobs are scheduled, by using $\bigMdays$ and $\bigMtime$.
\begin{align}
    & \delta_{i} \leq \delta_j + \bigMdays(2-z_{q_i}-z_{q_j}), && \quad \forall \{i,j\} \in \precedenceRelations, \label{eq:precedence_days} \\
    & \tau_{i} + s_{i} \leq \tau_j + \bigMtime(\delta_j - \delta_{i}) + \bigMtime(2-z_{q_i}-z_{q_j}), && \quad \forall \{i,j\} \in \precedenceRelations. \label{eq:precedence_start_times}
\end{align}

Constraints \eqref{eq:min_interjob_days} and \eqref{eq:max_interjob_days} ensure that a minimum or maximum allowed number of days, $\Delta d^-_{ij}$ or $\Delta d^+_{ij}$, between two jobs $i,j \in \jobs$ is respected, where  $\minInterjobDays, \maxInterjobDays \subseteq \jobs \times \jobs$ indicate the sets of job pairs for which such constraints exist. Note that these constraints are only enforced if both corresponding jobs are scheduled, by using $\bigMdays$. These constraints can be used to model that a treatment can be scheduled at most one day after a preceding consultation, and at most one day after a preceding blood draw, and to model a pattern of a fixed number of days between multiple treatments in a treatment protocol. When a treatment protocol consisting of a series of treatments is ordered, it might be the case that the first treatment receives a range of possible dates, and the following treatments must follow a pattern with for example exactly a weekly interval, modeled using the minimum and maximum number of days between the corresponding jobs. To prevent cases where one treatment cannot be scheduled, and the next can then be scheduled at any time, we add Constraints \eqref{eq:no_gaps_in_interjob_days_patterns}. Thereby, if job $j$ must be scheduled a minimum or maximum number of days after job $i$, job $j$ can only be scheduled if job $i$ is scheduled.
\begin{align}
    & \delta_j - \delta_i \geq \Delta d_{ij}^- - \bigMdays(2-z_{q_i}-z_{q_j}), && \quad \forall \{i,j\} \in \minInterjobDays, \label{eq:min_interjob_days} \\
    & \delta_j - \delta_i \leq \Delta d_{ij}^+ + \bigMdays(2-z_{q_i}-z_{q_j}), && \quad \forall \{i,j\} \in \maxInterjobDays, \label{eq:max_interjob_days} \\
    & z_{q_j} \leq z_{q_i}, && \quad \forall \{i,j\} \in \minInterjobDays \cup \maxInterjobDays: q_i \neq q_j. \label{eq:no_gaps_in_interjob_days_patterns}
\end{align}

Constraints \eqref{eq:general_resource_constraint} form the resource constraints for all resources that no jobs have to be explicitly assigned to. In our case, these are resources related to the blood collection, laboratory and pharmacy. For each resource $r \in \resources$, and for each day $d \in \days$ and time slot $t \in \timeSlotsOnDay$, the resource usage $g_{rj}$ of jobs $j \in \jobs$ that are active at the corresponding day and time slot may not exceed the corresponding resource capacity $c_{rdt}$. For each resource $r \in \resources$, the set $\resourceJobs \subseteq \jobs$ only contains those jobs $j$ for which $g_{rj}>0$. Note that due to this general formulation of resource constraints, in combination with the precedence constraints and the explicit scheduling of tasks like blood collection, blood tests and treatment preparation within the model, we do not require very specific constraints to model the dependencies of appointments on these resources and their opening hours.
\begin{equation}
    \sum_{j \in \resourceJobs} \sum_{t' = 1}^{s_j} x_{jd(t - t' + 1)} g_{rj} \leq c_{rdt}, \quad \forall r \in \resources, d \in \days, t \in \timeSlotsOnDay. \label{eq:general_resource_constraint} \\
\end{equation}

Let $\outpatientClinicJobs \subseteq \jobs$ indicate jobs to be scheduled at the outpatient clinic (OC). Each outpatient clinic job must be assigned to an outpatient clinician, which can either be a doctor or a nurse practitioner. The set of outpatient clinicians is denoted by $\outpatientClinicians$. Every outpatient clinic job $j \in \outpatientClinicJobs$ has its own set of allowed outpatient clinicians $\outpatientClinicians_j \subseteq \outpatientClinicians$ it can be assigned to. In practice, this set often consists of one outpatient clinician. We introduce binary decision variables $y_{jdto}$ for each outpatient clinic job $j \in \outpatientClinicJobs$, day $d \in \days$, start time $t \in \timeSlotsOnDay$ and outpatient clinician $o \in \outpatientClinicians_j$ to indicate if job $j$ is assigned to outpatient clinician $o$ on day $d$ at start time $t$. By Constraints \eqref{eq:x_y_o_link}, we ensure that job $j$ is assigned to exactly one outpatient clinician $o$ on day $d$ at start time $t$ if it is scheduled on that day at that start time according to the corresponding decision variable $x_{jdt}$, and to no outpatient clinician otherwise. An outpatient clinician can only see one patient at a time, and only within the predetermined consultation hours, which is ensured by Constraints \eqref{eq:outpatient_clinician_resource_capacities}, where $c_{odt}$ indicates the binary capacity of outpatient clinician $o \in \outpatientClinicians$ on day $d \in \days$ at time slot $t \in \timeSlotsOnDay$.
\begin{align}
    & \sum_{o \in \outpatientClinicians_j} y_{jdto} = x_{jdt}, && \quad \forall j \in \outpatientClinicJobs, d \in \days, t \in \timeSlotsOnDay, \label{eq:x_y_o_link} \\
    & \sum_{j \in \outpatientClinicJobs} \sum_{t' = 1}^{s_j} y_{jd(t - t' + 1)o} \leq c_{odt}, && \quad \forall d \in \days, t \in \timeSlotsOnDay, o \in \outpatientClinicians. \label{eq:outpatient_clinician_resource_capacities}
\end{align}

Similary, we let $\dayTreatmentCenterJobs \subseteq \jobs$ be the set of jobs to be scheduled at the day treatment center. Each DTC job has to be assigned to a treatment place, which is either a chair or a bed at the DTC. The set of treatment places is denoted by $\treatmentPlaces$. Every DTC job $j \in \dayTreatmentCenterJobs$ has its own set of allowed treatment places $\treatmentPlaces_j \subseteq \treatmentPlaces$ it can be assigned to. This can for example be the subset of treatment beds, $\beds \subseteq \treatmentPlaces$, for treatments that require the use of a bed. We introduce binary decision variables $y_{jdtf}$ for each treatment job $j \in \dayTreatmentCenterJobs$, day $d \in \days$, start time $t \in \timeSlotsOnDay$ and treatment place $f \in \treatmentPlaces_j$ to indicate if job $j$ is assigned to treatment place $f$ on day $d$ at start time $t$. By Constraints \eqref{eq:x_y_f_link}, we ensure that job $j$ is assigned to exactly one treatment place $f$ on day $d$ at start time $t$ if it is scheduled on that day at that start time according to the corresponding decision variable $x_{jdt}$, and to no treatment place otherwise. 
\begin{equation}
    \sum_{f \in \treatmentPlaces_j} y_{jdtf} = x_{jdt}, \quad \forall j \in \dayTreatmentCenterJobs, d \in \days, t \in \timeSlotsOnDay. \label{eq:x_y_f_link}
\end{equation}

The treatment places at the DTC are divided into groups of chairs and beds, called treatment blocks. We denote the set of treatment blocks by $\blocks$, where each treatment block $b \in \blocks$ is a subset $b \subseteq \treatmentPlaces$ of the treatment places and the set of treatment blocks is a partition of the set of treatment places, i.e. $\cup_{b \in \blocks} b = \treatmentPlaces$. At the day treatment center, the rule is that at most one treatment can start per time slot (of 15 minutes) per treatment block. This is enforced by Constraints \eqref{eq:at_most_one_treatment_start}. For each treatment place $f \in \treatmentPlaces$, and for each day $d \in \days$ and time slot $t \in \timeSlotsOnDay$, the number of active treatments at the corresponding day and time slot may not exceed the treatment place capacity $c_{fdt}$ on that day at that time slot. The treatment place capacity is a binary parameter that indicates if the treatment place is available at the corresponding day and time, which is usually determined by the DTC opening hours. This is enforced by Constraints \eqref{eq:treatment_place_capacity}.
\begin{align}
    & \sum_{f \in b}\sum_{j \in \dayTreatmentCenterJobs: f \in \treatmentPlaces_j} y_{jdtf} \leq 1, && \quad \forall d \in \days, t \in \timeSlotsOnDay, b \in \blocks, \label{eq:at_most_one_treatment_start} \\
    & \sum_{j \in \dayTreatmentCenterJobs: f \in \treatmentPlaces_j} \sum_{t' = 1}^{s_j} y_{jd(t - t' + 1)f} \leq c_{fdt}, && \quad \forall d \in \days, t \in \timeSlotsOnDay, f \in \treatmentPlaces. \label{eq:treatment_place_capacity}
\end{align}

The first and foremost objective of the scheduling problem, $\objective_1$, is to schedule as many of the ordered appointments as possible, and thus to minimize the number of non-scheduled patient pathways:
\begin{equation}
    \min \objective_1 = \min \sum_{q \in \projects} (1-z_q). \label{eq:non_scheduled_projects_objective}
\end{equation}

To also take into account that longer patient pathways may be more difficult to schedule, and thus are less desirable to be left non-scheduled, we add a second objective, $\objective_2$, to minimize the total duration of all non-scheduled jobs:
\begin{equation}
    \min \objective_2 = \min \sum_{j \in \jobs} s_j (1-z_{q_j}). \label{eq:non-scheduled_job_time_objective}
\end{equation}

Note that we do not consider different levels of priority or urgency for different patients. The reason for this is that an automated scheduling tool using this model is not meant to replace human planners, but to schedule as much as possible automatically within the constraints it is given. The planners are assumed to schedule the remaining non-scheduled pathways manually, making scheduling decisions that a scheduling tool would not be authorized to make independently, e.g. violating constraints in consultation with involved colleagues where needed.

The third objective is to maximize the number of patients who have their whole pathways scheduled on one day. Given that a pathway can span at most two consecutive days for blood analyses and consultations to be valid for subsequent treatments, we can model this by minimizing the difference between the earliest and latest day on which a patient pathway's job is scheduled that requires the patient's physical presence. The jobs within patient pathway $q \in \projects$ that require the patient's physical presence are denoted by $\physicalJobs_q$. For this objective, $\objective_3$, we introduce nonnegative auxiliary variables $\alpha_q$ for each patient pathway $q \in \projects$, which is forced to be equal to the largest difference in the job days between all physical jobs $i,j \in \physicalJobs_q$ in patient pathway $q \in \projects$ by Constraints \eqref{eq:alpha_project_physical_job_days_differences}. The objective is then to minimize these differences, see \cref{eq:project_multiple_days_objective}. Note that by Constraints \eqref{eq:x_delta_link} both $\delta_j$ and $\delta_i$ are set to 0 for pathways that are not scheduled.
\begin{align}
    &\alpha_q \geq \delta_j - \delta_i, && \quad \forall q \in \projects, i,j \in \physicalJobs_q: i \neq j, \label{eq:alpha_project_physical_job_days_differences} \\
    &\min \objective_3 = \min \sum_{q \in \projects} \alpha_q. \label{eq:project_multiple_days_objective}
\end{align}
As fourth objective, $\objective_4$, the total patient waiting time is minimized. To compute the waiting time, we introduce nonnegative auxiliary variables $\gamma^-_{qd}$, $\gamma^+_{qd}$ and $\beta_{qd}$ for each patient pathway $q \in \projects$ and day $d \in \days$. These variables represent the starting time, end time and waiting time in unit of time slots of patient pathway $q$ on day $d$, respectively. In Constraints \eqref{eq:project_day_start_time}, the starting time $\gamma^-_{qd}$ is determined as the earliest start time of any physical job within patient pathway $q$ that is scheduled on day $d$. The end time $\gamma^+_{qd}$ is determined as the latest end time of any physical job within patient pathway $q$ that is scheduled on day $d$ in Constraints \eqref{eq:project_day_end_time}. The waiting time $\beta_{qd}$ of patient pathway $q$ on day $d$ is then calculated as the difference between the corresponding start and end time, minus the processing times of the physical jobs scheduled on day $d$, as shown in Constraints \eqref{eq:project_day_waiting_time}. Note that if there are no physical jobs for patient pathway $q$ on day $d$, there are virtually no constraints on $\gamma^-_{qd}$ and $\gamma^+_{qd}$, so they can both be set equal to the same value in $[0, M^{\mathrm{time}}]$, resulting in $\beta_{qd}=0$.
\begin{align}
    & \gamma_{qd}^- \leq \tau_j + \bigMtime \left(1 - \sum_{t \in \timeSlotsOnDay} x_{jdt} \right), && \quad \forall q \in \projects, d \in \days, j \in \physicalJobs_q, \label{eq:project_day_start_time} \\ 
    & \gamma_{qd}^+ \geq \tau_j + s_j - \bigMtime \left(1 - \sum_{t \in \timeSlotsOnDay} x_{jdt} \right), && \quad \forall q \in \projects, d \in \days, j \in \physicalJobs_q, \label{eq:project_day_end_time} \\
    & \beta_{qd} \geq \gamma_{qd}^+ - \gamma_{qd}^- - \sum_{j \in \physicalJobs_q} \sum_{t \in \timeSlotsOnDay} x_{jdt} s_j, && \quad \forall q \in \projects, d \in \days, \label{eq:project_day_waiting_time} \\
    & \min \objective_4 = \min \sum_{q \in \projects} \sum_{d \in \days} \beta_{qd}. \label{eq:project_waiting_time_objective}
\end{align}

The fifth objective, $\objective_5$, is to divide the workload for the day treatment center evenly over the day, separately for each treatment block. We introduce nonnegative auxiliary variables $\zeta_{bdt}$ to indicate the excess in workload over half of the treatment block capacity $c_{bdt}$ multiplied by parameter $\mu_{bdt}$, for treatment block $b \in \blocks$, on day $d \in \days$ at time slot $t \in \timeSlotsOnDay$. Here, the workload is counted as the number of active treatments at the corresponding time slot. Note that the treatment block capacity $c_{bdt}$ is equal to the sum of the capacities $c_{fdt}$ for all treatment places $f$ in treatment block $b$, i.e. $c_{bdt}=\sum_{f \in b} c_{fdt}$. The values of $\zeta_{bdt}$ are determined by Constraints \eqref{eq:zeta_calculation}. The parameter $\mu_{bdt}$ can be chosen from $[0,2]$ for each treatment block $b$, day $d$, and time slot $t$, to specify relative desirability of workload at the given treatment block, day and time slot. For example, if any workload on block $b$ on day $d$ after 16:00 is undesirable, $\mu_{bdt}$ can be set to 0 for all time slots $t$ after 16:00. For the purpose of demonstrating the effectiveness of this objective to divide workload evenly over the day, we set $\mu_{bdt}=1$ for all treatment blocks $b \in \blocks$, days $d \in \days$ and time slots $t \in \timeSlotsOnDay$ in the remainder of this paper. Note that this objective has limited effect when the total workload is either very high, leading to very few time slots where half the treatment block capacities is \emph{not} exceeded, or very low, leading to no incentive to divide the workload more evenly further when there are very few time slots where half the treatment block capacities is exceeded.
\begin{align}
     & \zeta_{bdt} \geq \left( \sum_{f \in b} \sum_{j \in \dayTreatmentCenterJobs: f \in \treatmentPlaces_j} \sum_{t'=1}^{s_j} y_{jd(t-t'+1)f} \right) - \mu_{bdt} \frac{c_{bdt}}{2}, && \quad \forall d \in \days, t \in \timeSlotsOnDay, b \in \blocks, \label{eq:zeta_calculation} \\
    & \min \objective_5 = \min \sum_{b \in \blocks} \sum_{d \in \days} \sum_{t \in \timeSlotsOnDay} \zeta_{bdt}. \label{eq:zeta_objective}
\end{align}

The sixth objective, $\objective_6$, is aimed at dividing the workload for the day treatment center evenly over the treatment blocks, separately for the chairs and beds treatment blocks. We denote the set of chairs treatment blocks by $\chairblocks$ and the set of beds treatment blocks by $\bedblocks$, such that $\chairblocks \cup \bedblocks = \blocks$. We introduce nonnegative auxiliary variables $\epsilon^{\mathrm{chairs}}_d$ and $\epsilon^{\mathrm{beds}}_d$ for each day $d \in \days$, that denote the maximum workload of any chairs or beds treatment block, respectively, where the  workload for a single block is determined by counting the treatment starts. The values of $\epsilon^{\mathrm{chairs}}_d$ and $\epsilon^{\mathrm{beds}}_d$ for each day $d \in \days$ are bound by Constraints \eqref{eq:epsilon_chairs} and \eqref{eq:epsilon_beds}. The objective, shown in \cref{eq:epsilon_objective}, is to minimize these maxima.
\begin{align}
    & \epsilon_d^{\mathrm{chairs}} \geq \sum_{f \in b} \sum_{j \in \dayTreatmentCenterJobs: f \in \treatmentPlaces_j} \sum_{t \in \timeSlotsOnDay} y_{jdtf}, && \quad \forall d \in \days, b \in \chairblocks, \label{eq:epsilon_chairs} \\
    & \epsilon_d^{\mathrm{beds}} \geq \sum_{f \in b} \sum_{j \in \dayTreatmentCenterJobs: f \in \treatmentPlaces_j} \sum_{t \in \timeSlotsOnDay} y_{jdtf}, && \quad \forall d \in \days, b \in \bedblocks. \label{eq:epsilon_beds} \\
    & \min \objective_6 = \min \sum_{d \in \days} \epsilon_d^{\mathrm{chairs}} + \epsilon_d^{\mathrm{beds}}. \label{eq:epsilon_objective}
\end{align}

The seventh objective, $\objective_7$, is to divide the workload at the day treatment center evenly over the days in the planning horizon. We introduce auxiliary nonnegative variable $\eta$, indicating the maximum daily relative total workload. For each day $d \in \days$, the relative total workload is computed as the sum of the durations of all scheduled jobs $j \in \dayTreatmentCenterJobs$ on that day, divided by the total capacity of treatment places $f \in \treatmentPlaces$ on day $d$, denoted by $\lambda_d$. The total capacity on day $d \in \days$ is calculated as $\lambda_d=\sum_{f \in \treatmentPlaces} \sum_{t \in \timeSlotsOnDay} c_{fdt}$. We consider a relative workload because daily capacities may vary throughout the planning horizon. Constraints \eqref{eq:eta} ensure that $\eta$ is greater than the relative total workload on any day $d \in \days$. The objective, shown in \cref{eq:eta_objective}, is to minimize this maximum.
\begin{align}
    & \eta \geq \frac{1}{\lambda_d}\sum_{j \in \dayTreatmentCenterJobs} \sum_{t \in \timeSlotsOnDay} x_{jdt} s_j, && \quad \forall d \in \days, \label{eq:eta} \\
    & \min \objective_7 = \min \eta. \label{eq:eta_objective}
\end{align}

To combine the different objectives, each objective $\objective_i$ receives a weight $w_i$, and the combined objective is to minimize the weighted sum. We let $\mathcal{X}$ be the set of solutions that satisfy all constraints formulated above. The MILP can then be summarized as follows:
\begin{align}
    \min & \quad \sum_{i = 1}^7 w_i \objective_i, \\
    \mathrm{s.t.} & \quad \mathbf{x} \in \mathcal{X}.
\end{align}
The complete model and a notation table can be found in Supplementary Material \cref{sec:appendix_MILP}.

\section{Solution method}\label{sec:methods}
To improve computational efficiency and to simulate different workflow integrations, i.e. different numbers of patients that are scheduled simultaneously, we introduce a batch scheduling method. Let $\patients$ denote the set of patients for which appointments and tasks are requested. Each patient $p \in \patients$ can have multiple pathways of required appointments and tasks, denoted by $\projects_p \subset \projects$. In the batch scheduling method, the set of patients $\patients$ for which appointments are requested is divided into $K$ subsets, $\patients_1,...,\patients_K$, hereafter called batches, of equal size (up to a difference of 1). The number of batches $K$ can range from 1 to the number of patients. Note that these batches are similar to the waiting lists used by \textcite{hooshangi-tabrizi_improving_2020}.

For the considered planning horizon, we start with an empty schedule $\schedule$, and initialize a model $\model$ for $\schedule$ that includes all batch-overarching variables, constraints and objectives shown in \cref{tab:batch_scheduling_variables_constraints_and_objective_to_add_or_remove}, i.e. all variables, constraints and objectives related to resource capacity and workload. Then, we iteratively schedule the batches as follows: for each iteration $k \in \{1,...,K\}$, we first add batch $\patients_k$ of patients to model $\model$ by adding the batch-specific variables, constraints and objectives shown in \cref{tab:batch_scheduling_variables_constraints_and_objective_to_add_or_remove}, i.e. all variables, constraints and objectives related to scheduling and resource assignment, and adding batch-specific variables $x_{jdt}$, $y_{jdto}$ and $y_{jdtf}$ to the existing batch-overarching constraints. Second, we solve the problem modeled by $\model$, resulting in solution $\sigma_k$. Third, we add the day, start time and resource assignments in solution $\sigma_k$, defined by variables $x_{jdt}$, $y_{jdto}$ and $y_{jdtf}$, to schedule $\schedule$. Fourth, we fix the assignments in solution $\sigma_k$ in model $\model$, such that they cannot be altered in subsequent iterations. After $K$ iterations, the complete schedule $\schedule$ for all patients in $\patients$ is obtained, which includes the assignments of appointments and tasks to days, time slots and corresponding resources. The procedure is shown in \cref{alg:batch_scheduling_method}. 

Note that to keep the model size as small as possible in each iteration, \cref{alg-line:fix_assignments} requires removing all variables, constraints and objectives specific for batch $\patients_k$ from model $\model$, and replacing them by constants equal to their values in solution $\sigma_k$ obtained in \cref{alg-line:solve_model} in the batch-overarching constraints and objectives that remain in model $\model$. Here, all batch-specific variables, constraints and objectives shown in \cref{tab:batch_scheduling_variables_constraints_and_objective_to_add_or_remove} can be removed from the model, as they are only necessary to schedule the patients of the current batch. Only the values of variables $x_{jdt}$, $y_{jdto}$ and $y_{jdtf}$ are still required as constants in the batch-overarching constraints, which consider overall resource usage. Note that while, in this study, we solve model $\model$ in each iteration $k \in \{1,...,K\}$ (\cref{alg-line:solve_model}) using a commercial solver, any exact method or heuristic could be used that results in a feasible solution $\sigma_k$.
\begin{algorithm}
    \caption{Batch scheduling method}
    \label{alg:batch_scheduling_method}
    \begin{algorithmic}[1]
        \Require Patients to schedule $\patients$, number of batches $K$, empty schedule $\schedule$.
        \State Divide $\patients$ into $K$ batches $\patients_1, ..., \patients_K$ of equal size (up to a difference of 1).
        \State Initialize model $\model$ for schedule $\schedule$ with batch-overarching variables, objectives and constraints (see \cref{tab:batch_scheduling_variables_constraints_and_objective_to_add_or_remove}). \AlgLabel{alg-line:initialize_model}
        \For{$k=1,...,K$}
            \State Add variables, objectives and constraints for batch $\patients_k$ to $\model$ (see \cref{tab:batch_scheduling_variables_constraints_and_objective_to_add_or_remove}). \AlgLabel{alg-line:add_batch}
            \State Solve the problem modeled by $\model$ $\rightarrow$ solution $\sigma_k$. \AlgLabel{alg-line:solve_model}
            \State Add assignments of $\sigma_k$ to schedule $\schedule$.
            \State Fix assignments of $\sigma_k$ in $\model$. \AlgLabel{alg-line:fix_assignments}
        \EndFor
        \Ensure Final schedule $\schedule$.
    \end{algorithmic}
\end{algorithm}

\crefmultiformat{equation}{(#2#1#3)}{, (#2#1#3)}{, (#2#1#3)}{, (#2#1#3)}
\crefrangemultiformat{equation}{(#3#1#4)\,-\,(#5#2#6)}{, (#3#1#4)\,-\,(#5#2#6)}{, (#3#1#4)\,-\,(#5#2#6)}{, (#3#1#4)\,-\,(#5#2#6)}
\begin{table}[h]
    \centering
    \caption{Overview of variables, constraints and objectives that are added and removed in the batch scheduling approach shown in \cref{alg:batch_scheduling_method}.}
    \label{tab:batch_scheduling_variables_constraints_and_objective_to_add_or_remove}
    \makebox[\textwidth]{%
    \begin{tabularx}{1.04\textwidth}{p{2cm}|p{6.8cm}|p{2.6cm}|p{2.6cm}}
         \toprule
         & Variables & Constraints & Objectives \\
         \midrule
        Batch-overarching & \vspace{-0.7em}\begin{itemize}[nosep,leftmargin=*]
            \item $\zeta_{bdt}, \forall d \in \days, t \in \timeSlotsOnDay, b \in \blocks$
            \item $\epsilon^{\mathrm{chairs}}_d,\epsilon^{\mathrm{beds}}_d,\forall d \in \days$
            \item $\eta$
        \end{itemize} & \cref{eq:general_resource_constraint,eq:outpatient_clinician_resource_capacities,eq:treatment_place_capacity,eq:at_most_one_treatment_start,eq:zeta_calculation,eq:epsilon_chairs,eq:epsilon_beds,eq:eta} & \cref{eq:zeta_objective,eq:epsilon_objective,eq:eta_objective} \\
        \midrule
        Batch-specific for batch $\patients_k$ & For each $p \in \patients_k,q \in \projects_p$:
        \begin{itemize}[nosep,leftmargin=*]
            \item $x_{jdt},\forall j \in \jobs_q, d \in \days, t \in \timeSlotsOnDay$
            \item $\delta_j,\tau_j,\forall j \in \jobs_q$
            \item $y_{jdto},\forall j \in \outpatientClinicJobs_q, d \in \days, t \in \timeSlotsOnDay, o \in \outpatientClinicians_j$
            \item $y_{jdtf},\forall j \in \dayTreatmentCenterJobs_q, d \in \days, t \in \timeSlotsOnDay, f \in \treatmentPlaces_j$
            \item $z_q,\alpha_q$
            \item $\gamma^-_{qd},\gamma^+_{qd},\beta_{qd}, d \in \days$
        \end{itemize} & \raggedright\cref{eq:link_x_z,eq:x_delta_link,eq:x_tau_link,eq:delta_upper_and_lower_bound,eq:tau_upper_and_lower_bound,eq:precedence_days,eq:precedence_start_times,eq:min_interjob_days,eq:max_interjob_days,eq:no_gaps_in_interjob_days_patterns,eq:x_y_o_link,eq:x_y_f_link,eq:alpha_project_physical_job_days_differences,eq:project_day_start_time,eq:project_day_end_time,eq:project_day_waiting_time} & \cref{eq:non_scheduled_projects_objective,eq:non-scheduled_job_time_objective,eq:project_multiple_days_objective,eq:project_waiting_time_objective} \\
        \bottomrule
    \end{tabularx}
    }
\end{table}

\section{Results}\label{sec:results}
We test the described model and solution method through computational experiments. The historical data and test instances generated based on them are described in \cref{sec:data}. The results of the computational experiments using these test instances are described in \cref{sec:experimental_results}.

\subsection{Data}\label{sec:data}
Test instances are generated based on historical appointment data from the Erasmus MC oncology clinic. All scheduled appointments from 2022 through 2025 at the outpatient clinic (427.324) and the day treatment center (94.182) are used. For the outpatient clinic, three representative appointment types are considered, shown in \cref{tab:outpatient_clinic_appointment_types} together with their respective durations. Note that CPTel appointments do not require the patient's physical presence, and thus, are not in the set of physical jobs $\physicalJobs_q$ for pathways $q \in \projects$ that include them. For the day treatment center, 369 different treatment types are identified, with durations ranging from 15 to 510 minutes and averaging 106 minutes. Their relative frequencies of occurrence are computed, as well as how often they are scheduled on a chair or on a bed. Overall, 71\% of treatments are scheduled on chairs, and 29\% on beds. The treatment types are shown in Supplementary Material \cref{tab:treatment_types}. Note that for administrative checkups by outpatient clinicians, no appointments are scheduled, as they take very little time and they are performed at the clinicians' own convenience. The patient pathways and their relative frequencies of occurrence are shown in \cref{tab:patient_pathways}. Intakes for new patients are treated separately, such that each outpatient clinician should have a predetermined number of time slots of 40 minutes available for new patient intakes per week. Blood draw at the blood collection department, blood analysis at the laboratory and treatment preparation at the pharmacy are assumed to have the same duration for each patient, with durations as shown in \cref{tab:resources}. 
\begin{table}[h]
    \centering
    \caption{Outpatient clinic (OC) appointment types.}
    \label{tab:outpatient_clinic_appointment_types}
    \begin{tabular}{clc}
        \toprule
        OC appointment type & Description & Duration (minutes) \\
        \midrule
        CP & In-person consultation & 20 \\
        CPTel & Consultation by telephone & 10 \\
        NP & Intake of new patient & 40 \\
        \bottomrule
    \end{tabular}
\end{table}
\begin{table}[h]
\centering
\caption{Different types of patient pathways and their relative frequencies. ``Lab" implies a blood draw appointment and a subsequent blood analysis task. ``Treatment" implies a treatment appointment and a preceding pharmacy task.}
\label{tab:patient_pathways}
\begin{tabular}{l|cccS[table-format = 2.1, round-mode=places, round-precision=1]}
\toprule
Label               & Lab & Consultation type & Treatment & {Relative frequency (\%)} \\
\midrule
Lab-CP-Treatment    & \cmark   & CP                & \cmark         & 10.58              \\
Lab-CPTel-Treatment & \cmark   & CPTel             & \cmark         & 1.07               \\
Lab-CP              & \cmark   & CP                & \xmark         & 19.68              \\
Lab-CPTel           & \cmark   & CPTel             & \xmark         & 6.72               \\
CP-Treatment        & \xmark   & CP                & \cmark         & 1.45               \\
CPTel-Treatment     & \xmark   & CPTel             & \cmark         & 0.68               \\
CP                  & \xmark   & CP                & \xmark         & 16.14              \\
CPTel               & \xmark   & CPTel             & \xmark         & 36.40              \\
Lab-Treatment       & \cmark   & None              & \cmark         & 1.36               \\
Treatment           & \xmark   & None              & \cmark         & 5.91               \\
NP & \xmark & NP & \xmark & {N/A} \\
\bottomrule
\end{tabular}
\end{table}
\begin{table}[h]
    \centering
    \caption{Resource characteristics.}
    \label{tab:resources}
    \makebox[\textwidth][c]{%
    \begin{tabularx}{1.11\textwidth}{p{3cm}p{2cm}p{7cm}c}
    \toprule
        \multicolumn{1}{p{3cm}}{\makecell[l]{Resource}} & \multicolumn{1}{p{2cm}}{\makecell[l]{Available \\ hours}} & Capacity & Job duration [min] \\
    \midrule
        Blood collection & 7:30-17:15 & 100 & 30 \\
        Blood analysis & 7:00-19:00 & 100 & 60 \\
        Consultation rooms & 8:30-12:30; 13:30-16:30 & 100 & 10-40 \\
        Outpatient clinicians & 8:30-17:30 & Per available clinician: 1 during selected blocks of 8:30-13:30 and/or 13:30-17:30 & 10-40 \\
        Pharmacy & 7:00-16:00 & 100 & 75 \\
        Treatment places & 8:00-19:00 & Per chair/bed: 1 & 15-510 \\
        Treatment blocks & 8:00-19:00 & Per block: number of chairs/beds & 15-510 \\
    \bottomrule
    \end{tabularx}
    }
\end{table}

The relative frequencies of when outpatient clinicians hold consultation hours are based on the outpatient clinic schedule, and are shown in \cref{tab:consultation_hours_relative_frequencies}. Note that the consultation rooms are available until 12:30 in the morning and until 16:30 in the afternoon. However, in practice, clinicians often have several CPTel appointments after that. Therefore, we extend the consultation hours blocks by one hour, where in the last hour only CPTel appointments can be made. In the implementation, this is done by adding a consultation rooms resource, that is required by CP and NP consultation appointments, and is unavailable between 12:30 and 13:30 and after 16:30.
\begin{table}[h]
    \centering
    \caption{Relative frequencies (in \%) of consultation hours in different blocks throughout the week. For example, 10.9\% of the consultation hours are held on Monday morning.}
    \label{tab:consultation_hours_relative_frequencies}
    \begin{tabular}{l|S[table-format=2.1]S[table-format=2.1]S[table-format=2.1]S[table-format=2.1]S[table-format=2.1]}
    \toprule
        Day part & {Monday} & {Tuesday} & {Wednesday} & {Thursday} & {Friday} \\
    \midrule
        Morning (8:30-13:30) & 10.9
         & 8.7
         & 12.3
         & 11.6
         & 10.9
        \\
        Afternoon (13:30-17:30) & 10.5
         & 10.1
         & 9.8
         & 10.9
         & 4.3
        \\
    \bottomrule
    \end{tabular}
\end{table}

Capacities of the treatment blocks at the day treatment center are shown in \cref{tab:treatment_blocks} (regular capacity column), excluding one chair in block B and three isolation rooms with a bed in block G to be left unscheduled for emergency treatments or patients with special needs. Available hours of different resources are shown in \cref{tab:resources}. Note that these hours only apply to working days (Monday through Friday), as all resources are unavailable during the weekend.
\begin{table}[h]
    \centering
    \caption{Treatment block capacity, i.e. the number of chairs or beds.}
    \label{tab:treatment_blocks}
    \begin{tabular}{cccc}
    \toprule
        Label & Type & Regular capacity & Reduced capacity \\
    \midrule
        A & Chairs & 5 & 2 \\
        B & Chairs & 5 & 0 \\
        C & Chairs & 4 & 0 \\
        D & Chairs & 4 & 0 \\
    \midrule
        E & Beds & 5 & 1 \\
        F & Beds & 4 & 0 \\
        G & Beds & 4 & 0 \\
    \bottomrule
    \end{tabular}
\end{table}

For the test instances, a planning horizon of two weeks is chosen to keep results comprehensible while still being able to test the method's ability to schedule multiple patient pathways for the same patient in a weekly pattern. Based on the number of appointments at the outpatient clinic and day treatment center, the number of patients to be generated is set to 3200. Many patients have some pattern in the spacing between multiple pathways, which is typically less frequent than once every week. At the same time, the typical planning horizon is longer than two weeks. Therefore, to still capture the property that many patients have some pattern in their appointments for test instances with a planning horizon of two weeks, we give each patient a 50\% probability to have a patient pathway to be scheduled in only one of the two weeks, and a 50\% probability to have a patient pathway to be scheduled in both weeks with 7 days in between.

Overall, time is discretized into time slots of 5 minutes, which is the greatest common divisor of all appointment and task durations. However, because time slots of 15 minutes are standard at the day treatment center and treatment jobs all have durations that are multiples of 15 minutes, only 15-minute time slots are used for treatment jobs. In the implementation, this means that only time slots $t \in \timeSlotsOnDay$ with $t \text{ mod } 3 = 0$ are allowed start times for treatment jobs $j \in \dayTreatmentCenterJobs$. Note that this also prevents 5- or 10-minute gaps to occur within the DTC schedule where nothing can be scheduled anymore. Similarly, because the durations of the used OC appointments types have a greatest common divisor of 10 minutes, we only allow time slots $t \in \timeSlotsOnDay$ with $t \text{ mod } 2 = 0$ as start times for OC jobs $j \in \outpatientClinicJobs$, which prevents 5-minute gaps to occur in clinicians' schedules.

The first test instance is generated as follows. First, based on the historical data, 100 outpatient clinicians are generated by randomly choosing two blocks for consultation hours (weekday and morning or afternoon) per clinician using the relative frequencies shown in \cref{tab:consultation_hours_relative_frequencies}. Then 200 new patient (NP) jobs are generated, one per week per outpatient clinician. For the corresponding jobs $j \in \outpatientClinicJobs$, the lower and upper bounds for the job day $\delta_j$, $d_j^-$ and $d_j^+$, are set to the first and last day of the week they should be scheduled in. Each of the remaining 3000 patients is generated with a random patient pathway, sampled using the relative frequencies shown in \cref{tab:patient_pathways}; an outpatient clinician chosen uniformly at random (if the patient pathway contained an OC appointment); a treatment type, sampled using the relative frequencies shown in \cref{tab:treatment_types} (if the patient pathway contained a treatment); whether the patient requires the sampled patient pathway in both weeks or in one of the two, chosen with equal probability; an ordered date for the consultation (if present in the patient pathway) on a day on which the corresponding outpatient clinician is available or for the treatment (otherwise) on any day. If the patient requires one pathway, the ordered date is chosen uniformly at random in either of the two weeks. Both $d_j^-$ and $d_j^+$ are set equal to the ordered dates for corresponding OC jobs $j \in \outpatientClinicJobs$. For corresponding DTC jobs $j \in \dayTreatmentCenterJobs$, $d_j^-$ is set equal to the ordered date, and $d_j^+$ to one day after the ordered date. If the patient requires a pathway in both weeks, the consultation (if present in the pathway) or treatment (otherwise) of the first pathway receives an ordered date in the first week, and the two treatments (if present in the pathways) or consultations (otherwise) must be exactly 7 days apart. For each patient pathway that contains a consultation job $j \in \outpatientClinicJobs$, the set of allowed consultation clinicians $\outpatientClinicians_j$ is set to be equal to the singleton containing the chosen outpatient clinician. For each patient pathway that contains a treatment job, the set of allowed treatment places is set to be equal to either the set of treatment chairs, or the set of treatment beds, chosen with probabilities equal to the corresponding relative frequencies shown in \cref{tab:treatment_types}. We enforce that patient pathways are spread out over at most two days, and we assume that blood draw and consultation appointments within a patient pathway are always on the same day and that the ``Lab-Treatment" pathway is always on one day.

Resource capacities $c_{rdt}$ on days $d \in \days$ for time slots $t \in \timeSlotsOnDay$ for general resources $r \in \resources$ of blood collection, blood analysis, consultation rooms and pharmacy are set to 100 within their opening hours (see \cref{tab:resources}), and to 0 outside, where the resource requirements $g_{rj}$ for corresponding jobs $j \in \jobs$ is set to 1. This way, the opening hours are adhered to, while effectively no limit is imposed on the number of jobs that can be scheduled at these resources simultaneously. For outpatient clinicians $o \in \outpatientClinicians$ and treatment places $f \in \treatmentPlaces$, capacities $c_{odt}$ and $c_{fdt}$ on days $d \in \days$ for time slots $t \in \timeSlotsOnDay$ are set to 1 within their available hours (see \cref{tab:resources}), and to 0 outside. The capacities $c_{bdt}$ for treatment blocks $b \in \blocks$ are set to the number of treatment places within their available hours, and to 0 outside, for day $d \in \days$ and time slot $t \in \timeSlotsOnDay$, i.e. $c_{bdt}=\sum_{f \in \treatmentPlaces_b} c_{fdt}$, see \cref{tab:treatment_blocks}. 

Objective weights $w_i$ for objectives $\objective_i,i \in \{1,...,7\}$ are set as shown in \cref{tab:objective_weights}. We choose weights such that the most important objective is to schedule as much as possible of the ordered appointments (both in number of pathways and amount of job time) for which then as many pathways are to be scheduled on one day, followed by objectives to minimize patient waiting time and workload imbalances at the day treatment center. The relative importance of the objectives is further illustrated in the following comparisons. Scheduling 1 more patient pathway is equivalent to scheduling 100 more time slots (8 hours and 20 minutes) of job time. Scheduling 1 time slot of job time more is equivalent to 1 more patient pathway having all appointments on the same day. One more patient pathway having all appointments on the same day is equivalent to 100 fewer time slots of patient waiting time. Having 1 fewer time slot of patient waiting time is equivalent to having 1 fewer treatment of treatment block excess workload for 1 time slot, to reducing the maximum number of treatments in a treatment chairs/beds block on a day by 1, and to reducing the maximum daily utilization factor by 0.1\%.
\begin{table}[h]
    \centering
    \caption{Weights for the objectives used in the experiments.}
    \label{tab:objective_weights}
    \makebox[\textwidth][c]{%
    \begin{tabular}{clS[table-format=1e1]}
        \toprule
        Objective & Description & {Weight $w_i$}\\
        \midrule
        $\objective_1$ & Minimize the number of non-scheduled patient pathways & 1e4 \\
        $\objective_2$ & Minimize non-scheduled job time & 1e2 \\
        $\objective_3$ & Minimize the number of pathways spread over two days & 1e2 \\
        $\objective_4$ & Minimize patient waiting time & 1 \\
        $\objective_5$ & Minimize the DTC treatment block excess workload & 1 \\
        $\objective_6$ & Minimize the DTC maximum treatment block workload & 1 \\
        $\objective_7$ & Minimize the DTC maximum daily workload & 1e3 \\
        \bottomrule
    \end{tabular}
    }
\end{table}

Note that the distribution of patients over batches can affect the final schedule, as it determines the order in which patients are scheduled. We divide the set of patients randomly into batches, assuming that the patients' appointment orders arrive in a random order. In cases where the arrival order is known for a given set of patients, they could be divided into batches accordingly.

Additional instances are created with 3800 and 2600 patients (i.e. $3200(1 \pm 18.75\%$), to test the effect of a larger or smaller patient volume. In over 95\% of weeks in the historical data, the total number of appointments was within 18.75\% of the mean. Because these instances could not be solved in one batch using the available computational means, additional instances with 260, 320 and 380 patients are generated to test cases where all jobs could be scheduled in one batch, with 10 instead of 100 outpatient clinicians and the reduced instead of regular treatment block capacity shown in \cref{tab:treatment_blocks}.

Note that we create instances based on historical data, but do not make a direct comparison with clinical practice. Even though we can retrieve historical appointments, we currently lack data on historical resource availability and appointment orders. This information is required to make accurate comparisons as the appointment orders specify what flexibility was allowed when scheduling the appointments.

\subsection{Experimental results}\label{sec:experimental_results}
We perform computational experiments where we vary the sets of used objectives and the number of patients per scheduled batch, and use generated test instances with different patient volumes. \cref{sec:results_varying_objectives_and_batch_size} discusses results comparing different scenarios of used objectives and batch size based on regular patient volume instances. \cref{sec:results_varying_patient_volume_and_batch_size} discusses results comparing different batch sizes using instances that vary in patient volume. Note that we discuss results on instances that are generated based on historical data, but do not make direct comparisons with clinical practice.

\subsubsection{Varying used objectives and batch size}\label{sec:results_varying_objectives_and_batch_size}
\begin{figure}[h]
    \centering
%
%

\def\typeTaskSentinel{T}
\def\isTypeTask#1{%
  \edef\tmpTypeCheck{#1}%
  \ifx\tmpTypeCheck\typeTaskSentinel
    \expandafter\firstoftwoTT
  \else
    \expandafter\secondoftwoTT
  \fi
}
\long\def\firstoftwoTT#1#2{#1}
\long\def\secondoftwoTT#1#2{#2}


\begin{adjustbox}{center}
\begin{tikzpicture}[font=\sffamily]

\def\dayStart{7}      
\def\dayEnd{19}          
\def\hourW{0.6}          
\def\rowH{0.75}           
\def\dayGap{1.5}         
\def\numRows{6}          

\pgfmathsetmacro{\dayOneX}{0}
\pgfmathsetmacro{\panelWidth}{(\dayEnd-\dayStart)*\hourW}
\pgfmathsetmacro{\dayTwoX}{\panelWidth+\dayGap}
\pgfmathsetmacro{\bottomY}{-\numRows*\rowH}


\newcommand{\drawJob}[7]{%
  \pgfmathsetmacro{\xorig}{ifthenelse(#1==1,\dayOneX,\dayTwoX)}
  \pgfmathsetmacro{\xs}{\xorig+(#3-\dayStart)*\hourW}
  \pgfmathsetmacro{\xe}{\xs+#4*\hourW - 0.05*\hourW}
  \pgfmathsetmacro{\ytop}{-(#2-1)*\rowH-0.15}
  \pgfmathsetmacro{\ybot}{-(#2)*\rowH+0.15}
  \isTypeTask{#6}{%
    \draw[pattern=north east lines,pattern color=#7!85!black,
      preaction={fill=#7!15},
      draw=#7!85!black,thick,rounded corners=1.5pt]
  (\xs,\ybot) rectangle (\xe,\ytop)
  node[midway,font=\tiny,align=center,text=black]{#5};
  }{%
    \draw[fill=#7!55,draw=#7!85!black,rounded corners=1.5pt]
      (\xs,\ybot) rectangle (\xe,\ytop)
      node[midway,font=\small,align=center,text=black]{#5};
  }%
}

\newcommand{\drawPatientRow}[5]{%
  \pgfmathsetmacro{\rowytop}{-(#1-1)*\rowH}
  \pgfmathsetmacro{\rowybot}{-(#1)*\rowH}
  \pgfmathsetmacro{\rowymid}{(\rowytop+\rowybot)/2}
  \pgfmathsetmacro{\bgxmin}{\dayOneX-2.6}
  \pgfmathsetmacro{\bgxmax}{\dayTwoX+\panelWidth}
  \node[anchor=east,font=\small\bfseries] at (\dayOneX-0.3,\rowymid) {#2};
  \pgfmathsetmacro{\panelRightX}{\dayOneX+\panelWidth}
  \ifblank{#3}{}{\ifblank{#4}{}{\ifodd#5%
    \draw[dashed,gray!60,thick] (\panelRightX,\rowymid) -- (\dayTwoX,\rowymid);
  \fi }}%
  \foreach \s/\d/\lbl/\typ/\col in {#3} {\drawJob{1}{#1}{\s}{\d}{\lbl}{\typ}{\col}}
  \foreach \s/\d/\lbl/\typ/\col in {#4} {\drawJob{2}{#1}{\s}{\d}{\lbl}{\typ}{\col}}
}

\newcommand{\drawDayAxis}[2]{%
  \pgfmathsetmacro{\midX}{#1+\panelWidth/2}
  \pgfmathsetmacro{\rightX}{#1+\panelWidth}
  \node[font=\bfseries] at (\midX,1) {#2};
  \draw[black!70,thick] (#1,0.35) rectangle (\rightX,\bottomY);
  \foreach \h in {7,...,19} {
    \pgfmathsetmacro{\gx}{#1+(\h-\dayStart)*\hourW}
    \draw[gray!35] (\gx,0.35) -- (\gx,\bottomY);
    \ifodd\h
        \node[font=\tiny,black!70,anchor=south] at (\gx,0.4) {\h:00};
    \fi
  }
}

\newcommand{\drawLegendSwatch}[5]{%
  \pgfmathsetmacro{\xe}{#1+0.5}
  \pgfmathsetmacro{\ye}{#2-0.3}
  \isTypeTask{#4}{%
    \draw[pattern=north east lines,pattern color=#5!85!black,
      preaction={fill=#5!15},
      draw=#5!85!black,thick,rounded corners=1.5pt]
  (#1,#2) rectangle (\xe,\ye);
  }{%
    \draw[fill=#5!55,draw=#5!85!black,rounded corners=1.5pt] (#1,#2) rectangle (\xe,\ye);
  }%
  \pgfmathsetmacro{\lx}{#1+0.65}
  \pgfmathsetmacro{\ly}{(#2+\ye)/2}
  \node[anchor=west,font=\small] at (\lx,\ly) {#3};
}

\drawDayAxis{\dayOneX}{Day 1}
\drawDayAxis{\dayTwoX}{Day 2}





\drawPatientRow{1}{Patient 1}
  {8.83333/0.66667//A/okgreen}%
  {}%
  {1}

\drawPatientRow{2}{Patient 2}
  {10.66667/0.5//A/okblue, 11.16667/1//T/okorange, 12.16667/0.33333//A/okgreen}%
  {}%
  {1}

\drawPatientRow{3}{Patient 3}
  {13.66667/0.33333//A/okgreen, 14/1.25//T/okvermillion, 15.25/1//A/okpurple}%
  {}%
  {1}

\drawPatientRow{4}{Patient 4}
  {}%
  {12.666667/0.5//A/okblue, 13.166667/1//T/okorange, 14.166667/0.33333//A/okgreen, 14.5/1.25//T/okvermillion, 15.75/1.5//A/okpurple}%
  {1}

\drawPatientRow{5}{Patient 5}
  {14.66667/0.5//A/okblue, 15.166667/1//T/okorange, 16.166667/0.33333//A/okgreen}%
  {7/1.25//T/okvermillion, 18/1//A/okpurple}%
  {1}

\drawPatientRow{6}{Patient 6}
  {}%
  {13/0.5//A/okblue, 13.5/1//T/okorange, 14.5/0.16667//A/okgreen, 14.75/1.25//T/okvermillion, 16.25/2.5//A/okpurple}%
  {1}






\pgfmathsetmacro{\legY}{\bottomY-0.4}
\drawLegendSwatch{\dayOneX}{\legY}{Blood draw}{A}{okblue}
\drawLegendSwatch{\dayOneX+3.5}{\legY}{Blood analysis}{T}{okorange}
\drawLegendSwatch{\dayOneX+7.0}{\legY}{Consultation}{A}{okgreen}
\pgfmathsetmacro{\legYtwo}{\legY-0.5}
\drawLegendSwatch{\dayOneX}{\legYtwo}{Pharmacy}{T}{okvermillion}
\drawLegendSwatch{\dayOneX+3.5}{\legYtwo}{Treatment}{A}{okpurple}
\drawLegendSwatch{\dayOneX+7.0}{\legYtwo}{Task (vs. solid = appointment)}{T}{gray}

\end{tikzpicture}

\end{adjustbox}
\vspace{-1.7em}
    \caption{Illustration of scheduled tasks and appointments in the first two days of the planning horizon for six patients with different patient pathway types in one of the ten 3200-patients instances, obtained when scheduling in batches of 400 patients, while minimizing over all objectives. The pathway types per patient are as follows. 1: ``NP"; 2: ``Lab-CP"; 3: ``CP-Treatment"; 4 and 5: ``Lab-CP-Treatment"; 6: ``Lab-CPTel-Treatment". Patients 5 exhibits a pathway that is spread over two days. Patient 6 exhibits a pathway that has some additional waiting time besides the blood analysis and treatment preparation.}
    \label{fig:example_schedule}
\end{figure}
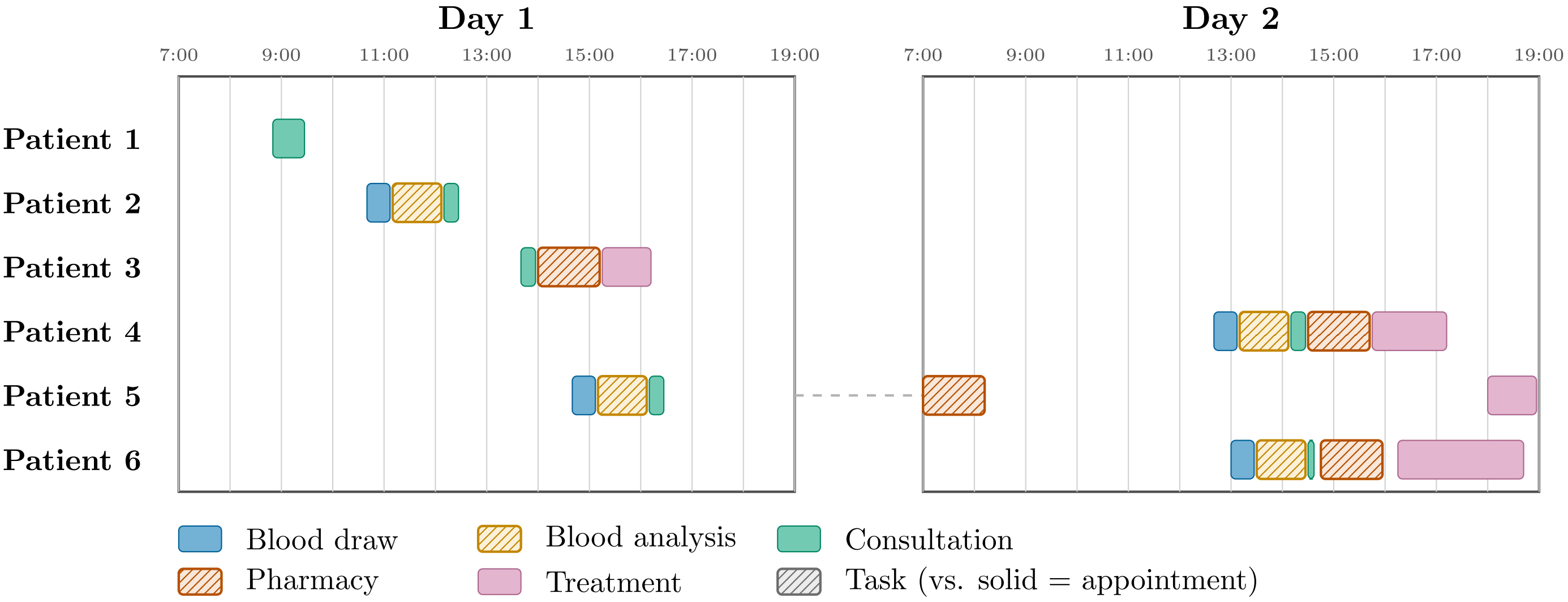

\begin{figure}[b]
    \centering
    \setcounter{sp}{0}
\begin{adjustbox}{center}
\pgfplotsset{
    small,
    xlabel={Number of patients per batch},
    xmode=log,
    grid=major,
    cycle list name=plot_cycle_list
}
\begin{tikzpicture}
    \begin{groupplot}[
        group style={
            group size=3 by 1, 
            horizontal sep=50pt,
        },
        small,
        grid=major,
    ]
        \nextgroupplot[
            boxplot,
            boxplot/draw direction=y,
            boxplot/box extend = 0.12,
            title={Patient waiting times},
            xlabel={},
            xtick={1},
            xticklabels={1},
            xmin=4.5, xmax=5.5,
            ylabel={Time [h]},
            ytick={0, 1.25, 3, 5, 7, 9},
            ymin=0,
            ymajorgrids,
            xminorgrids=false,
            xmajorgrids=false,
            cycle list name = boxplot_cycle_list,
            unbounded coords=discard,
            extra x ticks={
                4.72,
                4.86,
                5,
                5.14,
                5.28
                },
            extra x tick labels={
            }, 
            extra x tick style={
                tick label style={
                    yshift=1em,       
                    font=\tiny,
                },
                tick style={draw=none},
                grid=none,
            },
        ]
            \pgfplotstableread[col sep=semicolon]{data/waiting_times_between_consultation_and_treatment_on_same_day_combined_over_multiple_instances.csv}\waitingtimesfirst
            \foreach \numberofbatches/\xpos in {
                8/5
            } {
                \foreach \objectives/\offset in {
                    {obj123}/-2,
                    {obj124}/-1,
                    {obj1234}/0,
                    {obj12567}/1,
                    {obj1234567}/2
                } {
                    \addplot+[
                        boxplot,
                        boxplot/draw direction=y,
                        boxplot/box extend = 0.12,
                        boxplot/draw position={\xpos + \offset * 0.14},
                    ] table [y={p3200\objectives\numberofbatches}] {\waitingtimesfirst};
                }
            }
            \subplotlabel{p3200_average_waiting_times}{0.01}{1.04}
        \nextgroupplot[
            title={Average waiting time},
            xmode=log,
            ylabel={Time [h]},
            ymin=0,
            legend columns=-1,
            legend entries={
                {Obj. 1-3;},
                {Obj. 1,2,4;},
                {Obj. 1-4;},
                {Obj. 1,2,5-7;},
                {Obj. 1-7}
            },
            legend to name=named
        ]
            \pgfplotstableread[col sep=semicolon]{data/p3200_average_waiting_time_between_consultation_and_treatment_broader_averaged.csv}\mydata
            \addplot table [x=Number of patients per batch, y={Objectives 1-3}] {\mydata};
            \addplot table [x=Number of patients per batch, y={Objectives 124}] {\mydata};
            \addplot table [x=Number of patients per batch, y={Objectives 1-4}] {\mydata};
            \addplot table [x=Number of patients per batch, y={Objectives 125-7}] {\mydata};
            \addplot table [x=Number of patients per batch, y={Objectives 1-7}] {\mydata};
            \subplotlabel{p3200_average_waiting_times}{0.01}{1.04}
        \nextgroupplot[
            title={Waiting time more than 1.25h},
            xmode=log,
            ylabel={Time [min]},
            ymin=0,
            cycle list name=plot_cycle_list
        ]
            \pgfplotstableread[col sep=semicolon]{data/p3200_average_waiting_time_between_consultation_and_treatment_more_than_lower_bound_averaged.csv}\mydata
            \pgfplotsset{cycle list shift=1}
            \addplot table [x=Number of patients per batch, y={Objectives 124}] {\mydata};
            \addplot table [x=Number of patients per batch, y={Objectives 1-4}] {\mydata};
            \pgfplotsset{cycle list shift=2}
            \addplot table [x=Number of patients per batch, y={Objectives 1-7}] {\mydata};
            \subplotlabel{p3200_average_waiting_times}{0.85}{1.04}
    \end{groupplot}
\end{tikzpicture}%
\end{adjustbox}
\\
\ref{named}
\vspace{-0.5em}
    \caption{Waiting times between consultation and treatment for patient pathways in $\projects^*$ scheduled on the same day, (a) in box plots of the individual patient waiting times in the case of 400 patients per batch, (b) averaged over all these scheduled pathways and (c) averaged over all these scheduled pathways that are scheduled on one day minus 1.25h of treatment preparation (values for scenarios with objectives 1-3 and objectives 1, 2 and 5-7 are much higher than for the other scenarios and are omitted in this figure to be able to distinguish the shown scenarios).}
    \label{fig:p3200_average_waiting_times}
\end{figure}
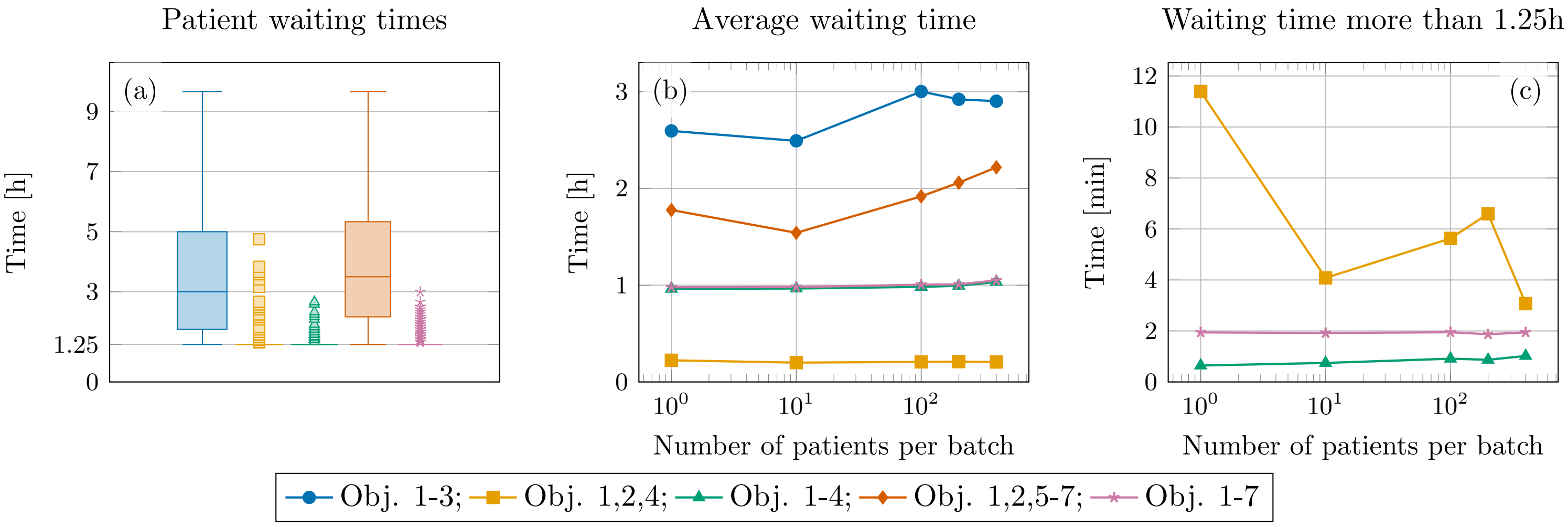

\begin{figure}[h]
    \centering


\newlength{\plotW}\setlength{\plotW}{6cm}
\newlength{\plotH}\setlength{\plotH}{\dimexpr\plotW*2/3\relax}

\setcounter{sp}{0}
\begin{adjustbox}{center}
\begin{tikzpicture}
    \pgfplotstableread[col sep=semicolon]{data/p3200_averaged_excess_workload_fraction_per_time_slot.csv}\excessworkloaddata
    \pgfplotstableread[col sep=semicolon]{data/p3200_utilization_factor_per_time_slot.csv}\utilizationfactorpertimeslot
    \begin{groupplot}[
        group style={
            group size=3 by 1, 
            horizontal sep=10pt,
            vertical sep=1.5cm,
        },
        ybar,
        small,
        width=\plotW,
        height=\plotH,
        xmin=450, xmax=1170,
        xtick={480,540,600,660,720,780,840,900,960,1020,1080,1140},
        xticklabels={08:00,09:00,10:00,11:00,12:00,13:00,14:00,15:00,16:00,17:00,18:00,19:00},
        xticklabel style={rotate=60, anchor=east},
        ymin=0, ymax=60,
        grid=major,
    ]
        \nextgroupplot[
            ylabel={Excess workload fraction (\%)},
            title={Objectives 1-4},
            bar width=15,
            cycle list shift=2
        ]
            \addplot table [x expr=\thisrow{time} * 5, y expr=\thisrow{p3200_obj_1-4} * 100] {\excessworkloaddata};
            \subplotlabel{p3200_average_treatment_place_utilization}{0.01}{1.04}
        \nextgroupplot[
            title={Objectives 1,2,5-7},
            yticklabels={},
            bar width=15,
            cycle list shift=3
        ]
            \addplot table [x expr=\thisrow{time} * 5, y expr=\thisrow{p3200_obj_125-7}* 100] {\excessworkloaddata};
            \subplotlabel{p3200_average_treatment_place_utilization}{0.01}{1.04}
        \nextgroupplot[
            title={Objectives 1-7},
            yticklabels={},
            bar width=15,
            cycle list shift=4
        ]
            \addplot table [x expr=\thisrow{time} * 5, y expr=\thisrow{p3200_obj_1-7}* 100] {\excessworkloaddata};
            \subplotlabel{p3200_average_treatment_place_utilization}{0.01}{1.04}
    \end{groupplot}
\end{tikzpicture}%
\end{adjustbox}
\vspace{-1.8em}
    \caption{Excess treatment block workload per time slot for different sets of used objectives. All figures are for the case of 400 patients per batch and averaged over all treatment blocks and days in the planning horizon.}
    \label{fig:p3200_average_treatment_place_utilization}
\end{figure}
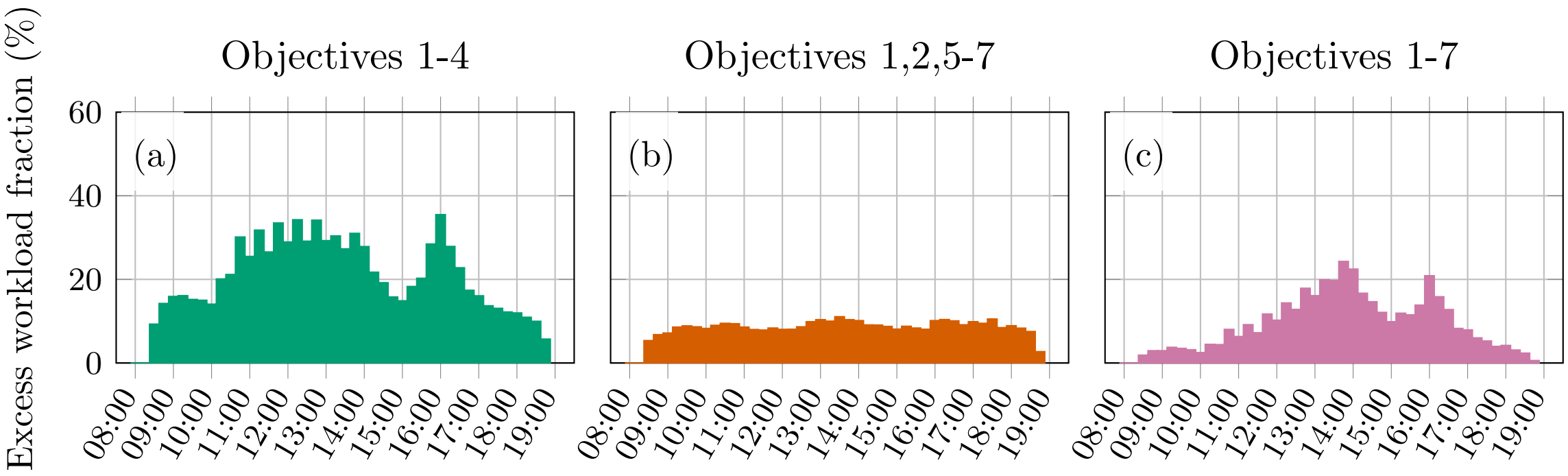

\begin{figure}[h]
    \centering
\setcounter{sp}{0}
\pgfplotsset{
    small,
    xlabel={Number of patients per batch},
    grid=major,
    cycle list name=plot_cycle_list,
}
\begin{adjustbox}{center}
\begin{tikzpicture}
    \begin{groupplot}[
        group style={
            group size=2 by 2, 
            horizontal sep=60pt,
            vertical sep=1.8cm,
        },
        small,
        grid=major,
    ]
        \nextgroupplot[
            title={Excess workload more than LB},
            ylabel={Excess workload fraction (\%pt.)},
            ymin=0, ymax=20,
            xmode=log,
            ytick={0, 5, 10, 15, 20},
            yticklabels={0, 5, 10, 15, 20},
            legend columns=-1,
            legend entries={{Obj. 1-3;},{Obj. 1,2,4;},{Obj. 1-4;},{Obj. 1,2,5-7;},{Obj. 1-7}},
            legend to name=legend_division_over_treatment_blocks,
        ]
            \pgfplotstableread[col sep=semicolon]{data/p3200_total_minus_LB_treatment_block_excess_workload_averaged.csv}\mydata
            \addplot table [x=Number of patients per batch, y expr=\thisrow{Objectives 1-3} * 100] {\mydata};
            \addplot table [x=Number of patients per batch, y expr=\thisrow{Objectives 1,2,4} * 100] {\mydata};
            \addplot table [x=Number of patients per batch, y expr=\thisrow{Objectives 1-4} * 100] {\mydata};
            \addplot table [x=Number of patients per batch, y expr=\thisrow{Objectives 1,2,5-7} * 100] {\mydata};
            \addplot table [x=Number of patients per batch, y expr=\thisrow{Objectives 1-7} * 100] {\mydata};
            \subplotlabel{p3200_division_over_treatment_blocks}{0.85}{1.04}
        \nextgroupplot[
            title={Division over chairs worse than LB},
            ylabel={(\%)},
            ymin=0,
            xmode=log,
        ]
            \pgfplotstableread[col sep=semicolon]{data/p3200_average_over_lower_bound_for_maximum_number_of_treatments_on_chair_block_averaged.csv}\mydata
            \addplot table [x=Number of patients per batch, y expr=\thisrow{Objectives 1-3}] {\mydata};
            \addplot table [x=Number of patients per batch, y expr=\thisrow{Objectives 1,2,4}] {\mydata};
            \addplot table [x=Number of patients per batch, y expr=\thisrow{Objectives 1-4}] {\mydata};
            \addplot table [x=Number of patients per batch, y expr=\thisrow{Objectives 1,2,5-7}] {\mydata};
            \addplot table [x=Number of patients per batch, y expr=\thisrow{Objectives 1-7}] {\mydata};
            \subplotlabel{p3200_division_over_treatment_blocks}{0.01}{1.04}
        \nextgroupplot[
            title={Division over beds worse than LB},
            ylabel={(\%)},
            ymin=0,
            xmode=log,
        ]
            \pgfplotstableread[col sep=semicolon]{data/p3200_average_over_lower_bound_for_maximum_number_of_treatments_on_bed_block_averaged.csv}\mydata
            \addplot table [x=Number of patients per batch, y expr=\thisrow{Objectives 1-3}] {\mydata};
            \addplot table [x=Number of patients per batch, y expr=\thisrow{Objectives 1,2,4}] {\mydata};
            \addplot table [x=Number of patients per batch, y expr=\thisrow{Objectives 1-4}] {\mydata};
            \addplot table [x=Number of patients per batch, y expr=\thisrow{Objectives 1,2,5-7}] {\mydata};
            \addplot table [x=Number of patients per batch, y expr=\thisrow{Objectives 1-7}] {\mydata};
            \subplotlabel{p3200_division_over_treatment_blocks}{0.01}{1.04}
        \nextgroupplot[
            title={Max. daily utilization factor more than LB},
            ylabel={Utilization factor (\%pt.)},
            ymin=0,
            xmode=log,
        ]
            \pgfplotstableread[col sep=semicolon]{data/p3200_division_over_days.csv}\mydata
            \addplot table [x=Number of patients per batch, y expr=\thisrow{Objectives 1-3}* 100] {\mydata};
            \addplot table [x=Number of patients per batch, y expr=\thisrow{Objectives 124}* 100] {\mydata};
            \addplot table [x=Number of patients per batch, y expr=\thisrow{Objectives 1-4}* 100] {\mydata};
            \addplot table [x=Number of patients per batch, y expr=\thisrow{Objectives 125-7}* 100] {\mydata};
            \addplot table [x=Number of patients per batch, y expr=\thisrow{Objectives 1-7}* 100] {\mydata};
            \subplotlabel{p3200_division_over_treatment_blocks}{0.01}{1.04}
    \end{groupplot}%
    \node at ($(group c1r2.south)!0.5!(group c2r2.south) + (0,-1.5cm)$){\pgfplotslegendfromname{legend_division_over_treatment_blocks}};
\end{tikzpicture}%
\end{adjustbox}
\vspace{-1.6em}
    \caption{(a) Treatment block excess workload above lower bound (LB). (b)-(c) Treatment division over treatment chairs/beds blocks relative to their lower bound. (d) Maximum daily utilization factor in the planning horizon above lower bound.}
    \label{fig:p3200_division_over_treatment_blocks}
\end{figure}
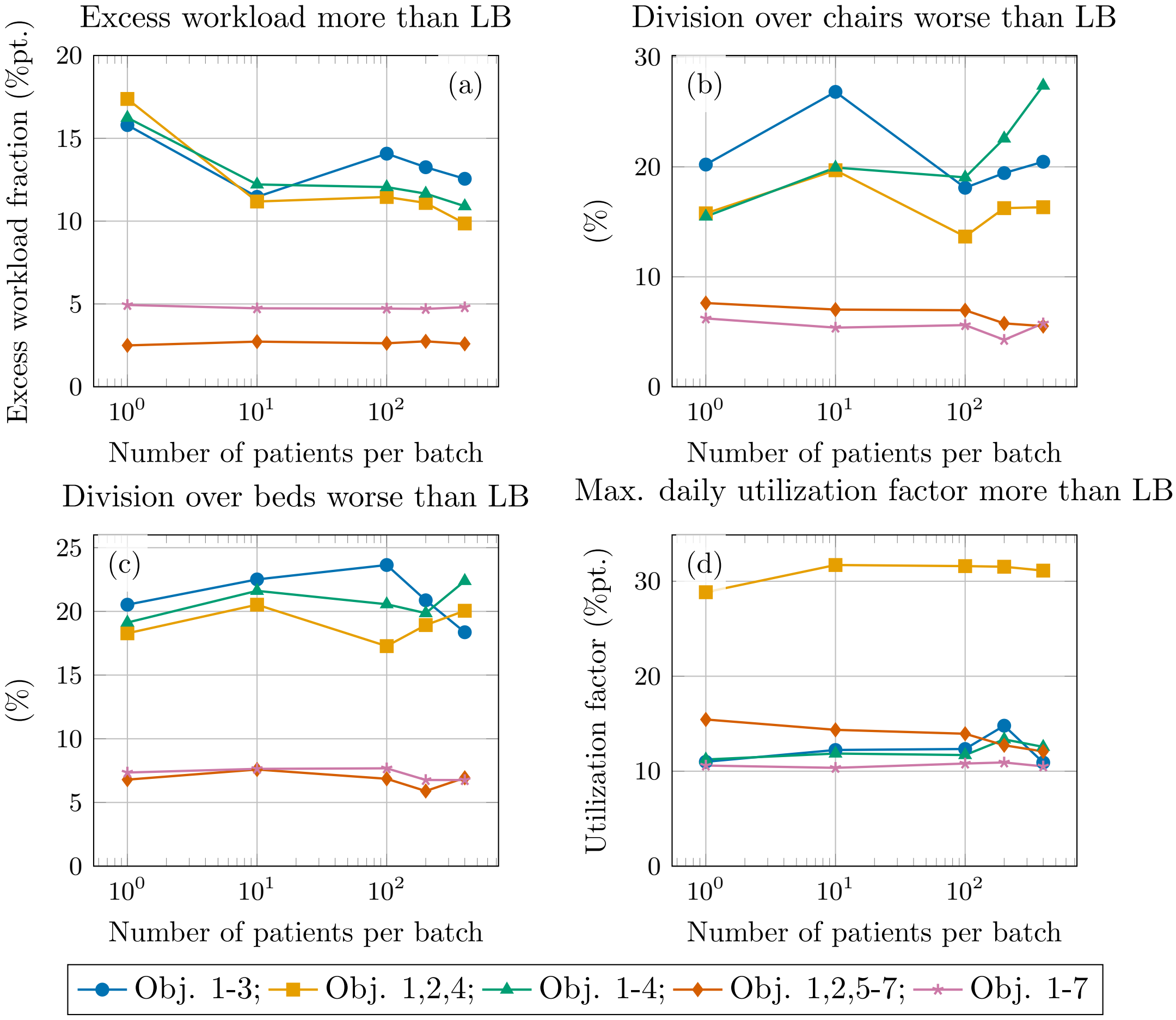

\begin{figure}[h!]
    \centering
    \setlength{\plotW}{6cm}
\setlength{\plotH}{\dimexpr\plotW*2/3\relax}

\setcounter{sp}{0}
\begin{adjustbox}{center}
\begin{tikzpicture}
    \pgfplotstableread[col sep=semicolon]{data/p3200_utilization_factor_per_day.csv}\mydata
    \begin{groupplot}[
        group style={
            group size=3 by 1, 
            horizontal sep=10pt
        }, 
        small,
        width=\plotW,
        height=\plotH,
        xlabel={Day},
        xtick={1,2,3,4,5,6,7,8,9,10,11,12},
        xticklabels={Mon,Tue,Wed,Thu,Fri,Sat,Sun,Mon,Tue,Wed,Thu,Fri},
        xticklabel style={rotate=60, anchor=east},
        ymin=0, ymax=0.8,
        grid=major,
        ybar,
    ]
        
        \nextgroupplot[
            ylabel={Utilization factor},
            title={Objectives 1-4},
            cycle list shift=2
        ]
        \addplot table [x=day, y={Objectives 1-4}] {\mydata};
        \subplotlabel{utilization_per_day}{0.01}{1.04}
        \nextgroupplot[
            yticklabels={},
            title={Objectives 1,2,5-7},
            cycle list shift=3
        ]
        \addplot table [x=day, y={Objectives 1,2,5-7}] {\mydata};
        \subplotlabel{utilization_per_day}{0.01}{1.04}
        \nextgroupplot[
            yticklabels={},
            title={Objectives 1-7},
            cycle list shift=4
        ]
        \addplot table [x=day, y={Objectives 1-7}] {\mydata};
        \subplotlabel{utilization_per_day}{0.01}{1.04}
    \end{groupplot}
\end{tikzpicture}%
\end{adjustbox}
\vspace{-1.8em}
    \caption{Division of day treatment center workload over days. The figures show the average treatment place utilization factor for each day in the planning horizon for one instance in the case of 400 patients per batch.}
    \label{fig:p3200_division_of_treatments_over_days}
\end{figure}
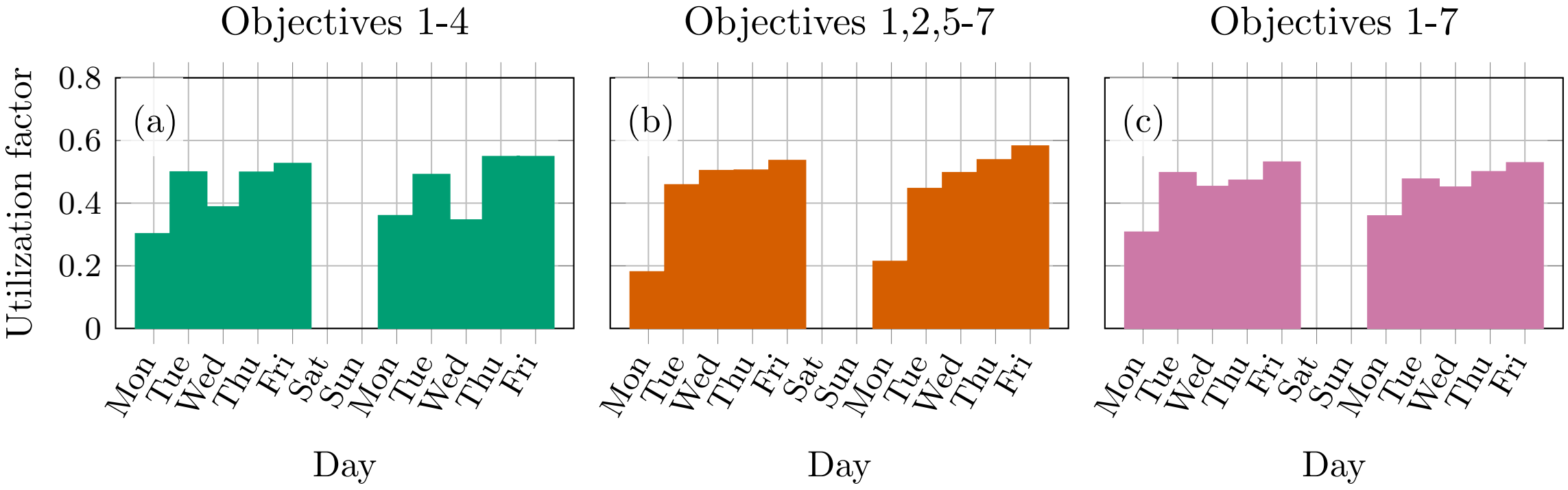

We perform computational experiments on 25 different scenarios that vary in the numbers of patients per scheduled batch and in the sets of used objectives. Note that the objectives of scheduling as many patient pathways and as much job time as possible are always used. Therefore, we discuss the results with respect to additionally using the remaining objectives (3-7, see \cref{tab:objective_weights}). Note that \cref{fig:p3200_average_treatment_place_utilization,fig:p3200_computation_times,fig:p3200_scheduled_pathways,fig:p3200_average_waiting_times,fig:p3200_division_over_treatment_blocks,fig:p3200_division_of_treatments_over_days} are all results averaged over ten 3200-patients instances, unless stated otherwise. \cref{fig:example_schedule} gives an illustration of scheduling output, while quantitative results are discussed in the rest of this section.

\cref{fig:p3200_computation_times} shows the computation times, which contain all steps shown in \cref{alg:batch_scheduling_method} (so not only solving the MILPs in \cref{alg-line:solve_model}). In almost all cases, the computation time per patient was below 1 second. A first trend we observe is that using more objectives increases the computation time, which is intuitive because additional objectives and corresponding variables and constraints generally increase the complexity of the optimization problems. Second, increasing the number of patients per batch generally increases the computation time due to the larger resulting optimization problems, except for the smallest batch size of 1 patient, where the additional overhead computations of adding and removing each batch possibly play a bigger role than the complexity of the individual MILPs.
\begin{figure}[h]
    \centering
\begin{tikzpicture}
\begin{axis}[
    title={Computation time per patient},
    xlabel={Number of patients per batch},
    ylabel={Time [s]},
    ymin=0,
    xmode=log,
    grid=major,
    small,
    legend pos=outer north east,
    legend cell align={left},
    cycle list name=plot_cycle_list, 
]

\pgfplotstableread[col sep=semicolon]{data/p3200_computation_times_averaged.csv}\mydata
\addplot table [x=Number of patients per batch, y=Objectives 1-3] {\mydata};
\addlegendentry{Obj. 1-3}

\addplot table [x=Number of patients per batch, y=Objectives 124] {\mydata};
\addlegendentry{Obj. 1,2,4}

\addplot table [x=Number of patients per batch, y=Objectives 1-4] {\mydata};
\addlegendentry{Obj. 1-4}

\addplot table [x=Number of patients per batch, y=Objectives 125-7] {\mydata};
\addlegendentry{Obj. 1,2,5-7}

\addplot table [x=Number of patients per batch, y=Objectives 1-7] {\mydata};
\addlegendentry{Obj. 1-7}

\end{axis}
\end{tikzpicture}%
\vspace{-1em}
    \caption{Computation times per patient in seconds.}
    \label{fig:p3200_computation_times}
\end{figure}
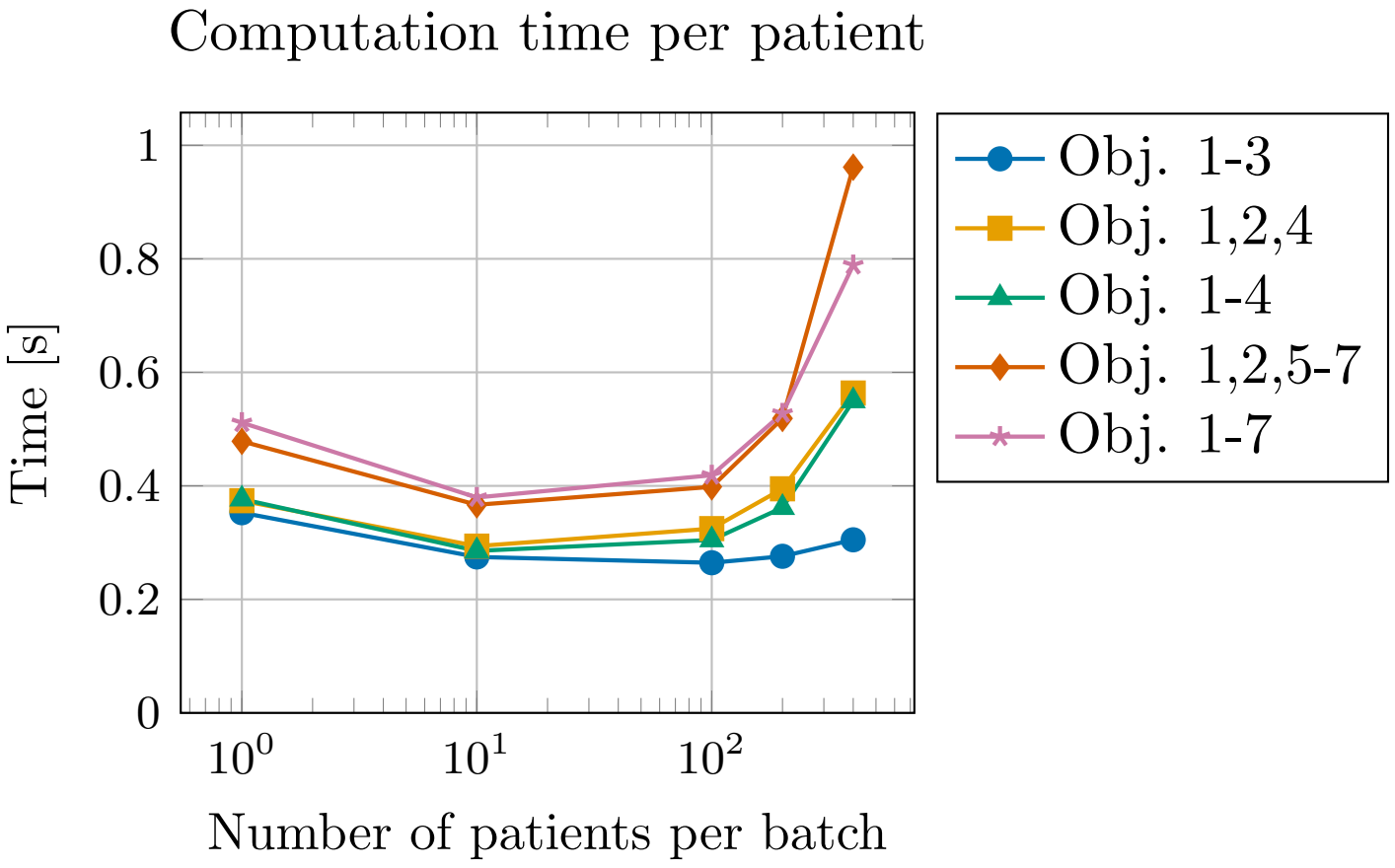
\begin{figure}[b]
    \centering
\pgfplotsset{
    small,
    xlabel={Number of patients per batch},
    xmode=log,
    grid=major,
    cycle list name=plot_cycle_list,
}
\setcounter{sp}{0}
\begin{adjustbox}{center}
\begin{tikzpicture}
    \begin{groupplot}[
        group style={
            group size=3 by 1, 
            horizontal sep=20pt,
        },
        small,
        grid=major,
    ]
        \nextgroupplot[
            title={Scheduled pathways},
            ylabel={(\%)},
            ytick={93,93.5,94,94.5,95,95.5,96},
            yticklabels={0,93.5,94,94.5,95,95.5,96},
            ymin=93, ymax=96,
            xmode=log,
            legend columns=-1,
            legend entries={{Obj. 1-3;},{Obj. 1,2,4;},{Obj. 1-4;},{Obj. 1,2,5-7;},{Obj. 1-7}},
            legend to name=legend_scheduled_pathways,
        ]
            \pgfplotstableread[col sep=semicolon]{data/p3200_scheduled_pathways_fractions_averaged.csv}\mydata
            \addplot table [x=Number of patients per batch, y expr=\thisrow{Objectives 1-3}*100] {\mydata};
            \addplot table [x=Number of patients per batch, y expr=\thisrow{Objectives 124}*100] {\mydata};
            \addplot table [x=Number of patients per batch, y expr=\thisrow{Objectives 1-4}*100] {\mydata};
            \addplot table [x=Number of patients per batch, y expr=\thisrow{Objectives 125-7}*100] {\mydata};
            \addplot table [x=Number of patients per batch, y expr=\thisrow{Objectives 1-7}*100] {\mydata};
            \subplotlabel{p3200_scheduled_pathways}{0.01}{1.04}
        \nextgroupplot[
            title={Scheduled job time},
            ytick={89,90,91,92,93,94},
            yticklabels={0,90,91,92,93,94},
            ymin=89, ymax=94,
            xmode=log,
        ]
            \pgfplotstableread[col sep=semicolon]{data/p3200_scheduled_job_time_fractions_averaged.csv}\mydata
            \addplot table [x=Number of patients per batch, y expr=\thisrow{Objectives 1-3}*100] {\mydata};
            \addplot table [x=Number of patients per batch, y expr=\thisrow{Objectives 124}*100] {\mydata};
            \addplot table [x=Number of patients per batch, y expr=\thisrow{Objectives 1-4}*100] {\mydata};
            \addplot table [x=Number of patients per batch, y expr=\thisrow{Objectives 125-7}*100] {\mydata};
            \addplot table [x=Number of patients per batch, y expr=\thisrow{Objectives 1-7}*100] {\mydata};
            \subplotlabel{p3200_scheduled_pathways}{0.01}{1.04}
        \nextgroupplot[
            title={Pathways on one day},
            ymin=0, ymax=100,
            xmode=log,
        ]
            \pgfplotstableread[col sep=semicolon]{data/p3200_all_on_one_day_fractions_averaged.csv}\mydata
            \addplot table [x=Number of patients per batch, y expr=\thisrow{Objectives 1-3}*100] {\mydata};
            \addplot table [x=Number of patients per batch, y expr=\thisrow{Objectives 124}*100] {\mydata};
            \addplot table [x=Number of patients per batch, y expr=\thisrow{Objectives 1-4}*100] {\mydata};
            \addplot table [x=Number of patients per batch, y expr=\thisrow{Objectives 125-7}*100] {\mydata};
            \addplot table [x=Number of patients per batch, y expr=\thisrow{Objectives 1-7}*100] {\mydata};
            \subplotlabel{p3200_scheduled_pathways}{0.01}{1.04}
    \end{groupplot}%
    \coordinate (origin-axis-break) at (group c1r1.south west);
    \draw[white, line width=2.5pt] ($(origin-axis-break)+(-0.15cm, 0.32cm)$) -- ($(origin-axis-break)+(0.15cm, 0.48cm)$);
    \draw[black] ($(origin-axis-break)+(-0.15cm, 0.37cm)$) -- ($(origin-axis-break)+(0.15cm, 0.53cm)$);
    \draw[black] ($(origin-axis-break)+(-0.15cm, 0.27cm)$) -- ($(origin-axis-break)+(0.15cm, 0.43cm)$);
    \coordinate (origin-axis-break) at (group c2r1.south west);
    \draw[white, line width=2.5pt] ($(origin-axis-break)+(-0.15cm, 0.32cm)$) -- ($(origin-axis-break)+(0.15cm, 0.48cm)$);
    \draw[black] ($(origin-axis-break)+(-0.15cm, 0.37cm)$) -- ($(origin-axis-break)+(0.15cm, 0.53cm)$);
    \draw[black] ($(origin-axis-break)+(-0.15cm, 0.27cm)$) -- ($(origin-axis-break)+(0.15cm, 0.43cm)$);
    \node at ($(group c2r1.south)+(0,-1.5cm)$) {\pgfplotslegendfromname{legend_scheduled_pathways}};
\end{tikzpicture}%
\end{adjustbox}
\vspace{-1.8em}
    \caption{(a) Percentages of patient pathways that are scheduled. (b) Percentages of job time that is scheduled. (c) Percentages of patient pathways in $\projects^*$ scheduled on one day, out of the patient pathways in $\projects^*$ that are scheduled.}
    \label{fig:p3200_scheduled_pathways}
\end{figure}
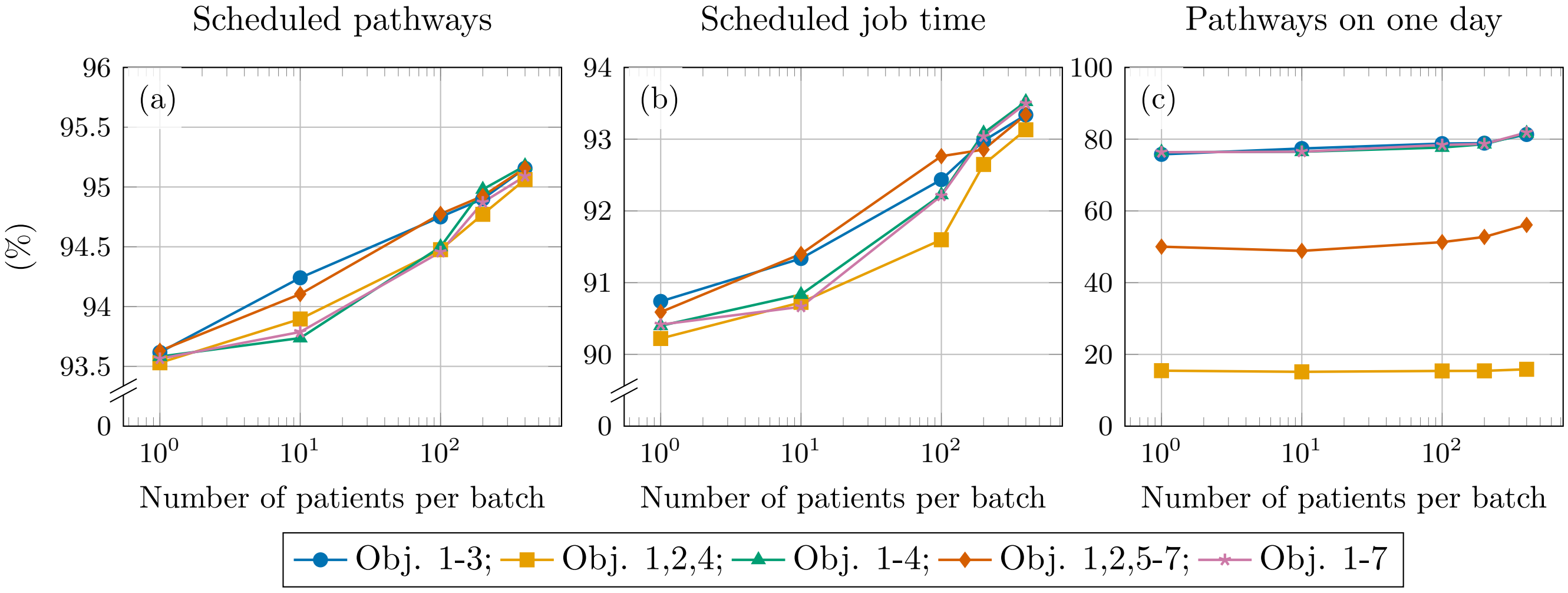

We now discuss all objective values and how they are affected by the batch size and objective functions used when optimizing. \cref{fig:p3200_scheduled_pathways_a,fig:p3200_scheduled_pathways_b} show the percentages of patient pathways and job times that are scheduled, respectively. In general, we find that increasing the number of patients per batch results in more scheduled patient pathways and job time. We define $\projects^* \subset \projects$ as the set of pathways that are relevant for Objectives 3 and 4, namely those with at least two physical appointments that include both consultation and treatment. Thus, $\projects^*$ contains pathways of type ``CP-Treatment", ``Lab-CP-Treatment" and ``Lab-CPTel-Treatment". \cref{fig:p3200_scheduled_pathways_c} shows the percentages of scheduled patient pathways in $\projects^*$ that are scheduled on one day. Scenarios that contain objective 3 ``All on one day" (Obj. 1-3, Obj. 1-4 and Obj. 1-7) achieve fractions around 80\%, generally slightly increasing with the number of patients per batch. Scenarios with objectives 1, 2 and 5-7 result in percentages around 50\%, which indicates that focusing on workload balancing objectives does not steer toward either scheduling pathways more on one day or scheduling them more over two days. Scenarios with objectives 1, 2 and 4 result in percentages between 16\% and 18\%. This illustrates the tradeoff between the ``All on one day" and patient waiting time objectives, as focusing only on patient waiting time will schedule most patients over two days, to remove the waiting time in between appointments on the same day.

\cref{fig:p3200_average_waiting_times_a} shows boxplots of waiting times between consultation and treatment appointments scheduled on the same day. Note that the minimum waiting time between consultation and treatment scheduled on the same day is 1.25 hours, i.e. the duration of treatment preparation at the pharmacy. Scenarios using objectives 1-3 and 1, 2 and 5-7, i.e. those not considering patient waiting times (objective 4), result in high median waiting times of several hours, and maximum waiting times up to around 9 hours. This can be explained by the fact that, in these scenarios, there is no incentive to reduce the waiting times. Scenarios using objectives 1, 2 and 4, 1-4, and 1-7, i.e. those considering patient waiting times, result in minimal median waiting times of 1.25 hours (these boxplots are all one line at 1.25 hours because by far most of the waiting times are exactly this minimal value), each with on average at most 3 occurrences of more than 2 hours waiting time per instance. Note that the sample sizes for scenarios with objectives 1, 2 and 4 are small because most of the pathways are scheduled over two days. \cref{fig:p3200_average_waiting_times} further shows the waiting times between consultation and treatment appointments scheduled on the same day averaged over all scheduled ``CP-Treatment", ``Lab-CP-Treatment" and ``Lab-CPTel-Treatment" pathways (b), and averaged over all these pathways that are scheduled on one day (c). Note that pathways with consultation and treatment scheduled on two consecutive days correspond to a waiting time of zero. Such pathways lower the overall averages shown in \cref{fig:p3200_average_waiting_times_b} and are therefore omitted for the averages shown in \cref{fig:p3200_average_waiting_times_c}. We find that adding more objectives besides the patient waiting times increases the total patient waiting time, due to scheduling more pathways on one day. However, it does not increase the average patient waiting times for pathways scheduled on one day.

\cref{fig:p3200_average_treatment_place_utilization} shows results that illustrate the effect of adding objective 5 to the objective function. Note that it shows the excess workload fraction per time slot, derived from $\zeta_{bdt}$, averaged over all treatment blocks $b \in \blocks$ and days $d \in \days$ in the planning horizon, where a value $v$ for a time slot $t \in \timeSlots$ means that the maximum of the utilization factor for that time slot and $50\%$ is, on average, $50\% + \frac{v}{2}$. A value of $0\%$ means that for every treatment block and day in the planning horizon the utilization factor for that time slot is at most $50\%$ and a value of $100\%$ means that for every treatment block and day in the planning horizon the utilization factor for that time slot is $100\%$.

\cref{fig:p3200_division_over_treatment_blocks_a,fig:p3200_division_over_treatment_blocks_b,fig:p3200_division_over_treatment_blocks_c} show overall results related to objectives 5 and 6, the treatment block excess workload and the division over treatment blocks, respectively. For both objectives, we compute a lower bound (LB). For objective 5, minimizing the excess workload, we compute the lower bound as the minimum excess workload required for the scheduled treatments, given their scheduled day and treatment block, if their total workload could be perfectly spread over the day, summed over all treatment blocks and days in the planning horizon. For example, if for some day and treatment block, the total duration of all treatments is 60\% of the treatment block capacity, then a perfectly even distribution of this treatment time over the day results in a 60\% utilization factor at every time slot, which is 10\% more than half of the treatment block capacity, and equivalent to 20\% of the possible excess workload (i.e. all workload above a 50\% utilization factor). \cref{fig:p3200_division_over_treatment_blocks_a} shows how much the obtained excess workload was more than the computed lower bound.

For objective 6, regarding the division of treatments over treatment blocks, we compute a separate lower bound for the division over chairs and the division over beds. For both groups, we compute the lower bound as the minimal maximum number of treatments scheduled within one block. For example, if there are 3 blocks of chairs, and 7 treatments scheduled on chairs, then there must be at least one block with at least 3 treatments scheduled. We average these values over the days in the planning horizon to obtain one lower bound value, separately for chairs and beds. \cref{fig:p3200_division_over_treatment_blocks_b,fig:p3200_division_over_treatment_blocks_c} show how much the obtained divisions over blocks of chairs and beds were worse than these lower bounds.

Based on \cref{fig:p3200_division_over_treatment_blocks_a,fig:p3200_division_over_treatment_blocks_b,fig:p3200_division_over_treatment_blocks_c}, we find that adding objectives 5 and 6 results in a better division of workload over the day with less excess workload, and a better division of treatments over the treatment blocks, both for chairs and beds. Furthermore, we find that using objectives 1-7 results in somewhat worse divisions over the day and treatment blocks compared to using only objectives 1, 2 and 5-7. This indicates that scheduling more patient pathways on one day and reduced waiting times requires a concession to these workload division objectives. 

\cref{fig:p3200_division_over_treatment_blocks_d,fig:p3200_division_of_treatments_over_days} show results related to objective 7. For this objective, we compute the daily treatment place utilization factors, meaning that, for each day separately, we sum the total duration of all scheduled treatments and divide it by the total capacity of all treatment chairs and beds on that day. The objective is then to minimize the maximum daily treatment place utilization factor. A general lower bound for objective 7 is summing the total duration of all scheduled treatments over all days and dividing it by the total capacity over all days. \cref{fig:p3200_division_over_treatment_blocks_d} shows how much the maximum utilization factor over all days in the planning horizon is more than this lower bound. 

Note that there is limited flexibility in dividing treatments over the days, given that each treatment has a range of at most 2 days on which they can be scheduled. Furthermore, as can also be observed in \cref{fig:p3200_division_of_treatments_over_days}, on Mondays and Fridays, there are no patient pathways that can continue from the previous day or continue on the next day, respectively, which naturally results in fewer and more treatments scheduled on these days, respectively. Interestingly, as can be seen in \cref{fig:p3200_division_over_treatment_blocks_d}, the maximum daily utilization factor is mostly worse when using objectives 1, 2 and 5-7 compared to using objectives 1-3, 1-4 or 1-7. This could partly be the result of a compromise being made between objectives 5-7. Additionally, adding the objective to schedule as many pathways on one day as possible might result in as many pathways scheduled on Mondays as possible, reducing the number of treatments that have to be scheduled at the end of the week. This would also explain that using objectives 1, 2 and 4 gives the worst division over days, as in those scenarios, pathways are scheduled as much as possible over two days to minimize waiting times.

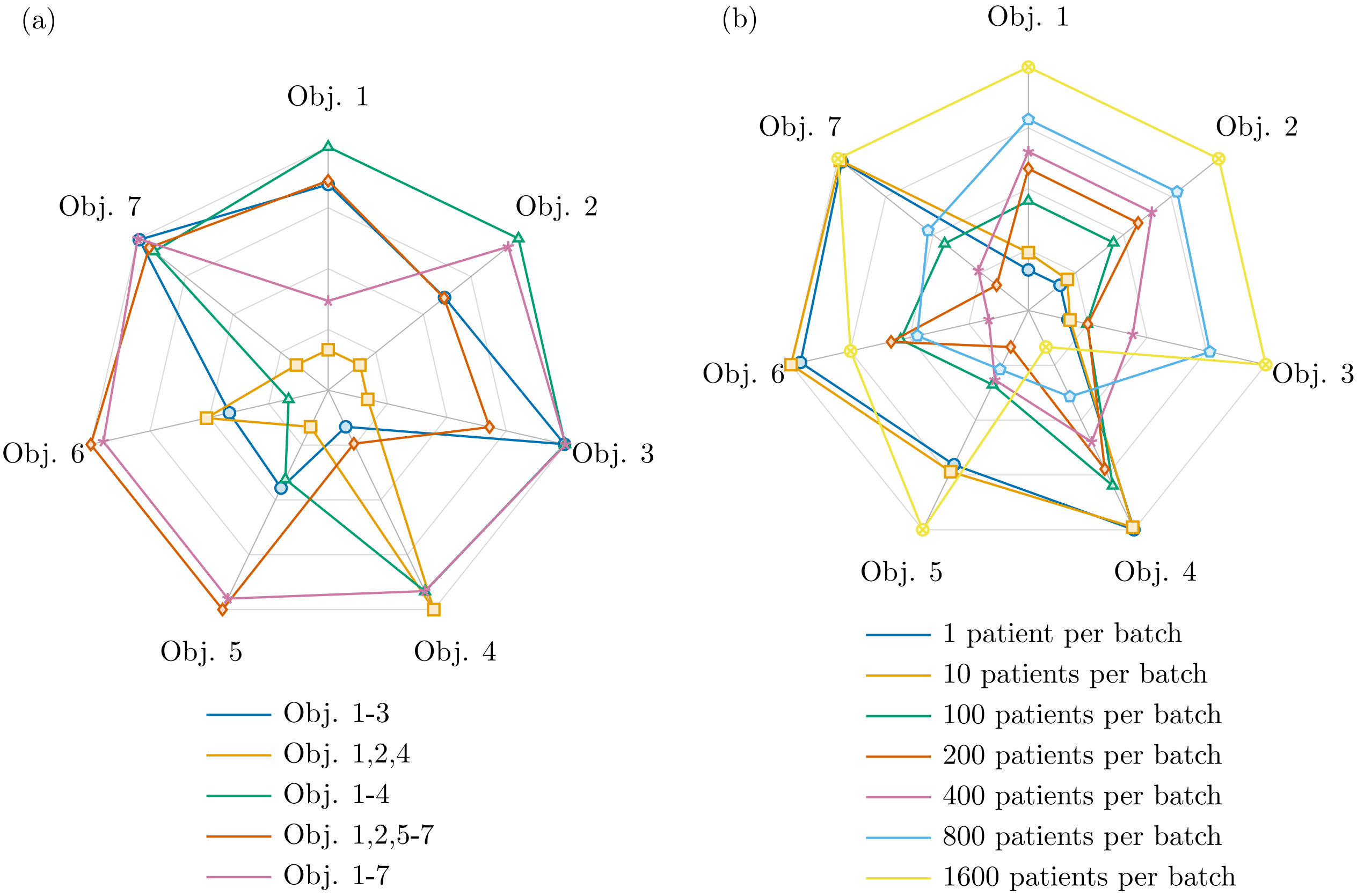
\begin{figure}[t!]
\begin{adjustbox}{center}
\makebox[1.05\textwidth][c]{%
\begin{subfigure}[t!]{0.5\textwidth}
\setcounter{sp}{0}
  \newcommand{\NumAxes}{7}
  \newcommand{\RadarRadius}{3}
  \def\AxisLabels{{"Obj. 1","Obj. 2","Obj. 3","Obj. 4","Obj. 5","Obj. 6","Obj. 7"}}
  \def\AxisMins{{-0.2,-0.2,-0.2,-0.2,-0.2,-0.2,-0.2}}
  \def\AxisMaxs{{1,1,1,1,1,1,1}}
  \def\ValuesA{{0.814814815,0.533777355,0.994652406,0,0.334858665,0.299401198,0.990765492}}
  \def\ValuesB{{0,0,0,1,0,0.415169661,0}}
  \def\ValuesC{{1,1,0.997860963,0.900504443,0.286796223,0,0.897326853}}
  \def\ValuesD{{0.833333333,0.530922931,0.615775401,0.092180672,1,1,0.928311057}}
  \def\ValuesE{{0.240740741,0.934982556,1,0.899006067,0.939889365,0.936127745,1}}

  \newcommand{\RadarPolygon}[3]{%
    \gdef\mycoords{}%
    \foreach \i in {1,...,\NumAxes}{%
      \pgfmathsetmacro{\ang}{90-(\i-1)*360/\NumAxes}%
      \pgfmathsetmacro{\amin}{\AxisMins[\i-1]}%
      \pgfmathsetmacro{\amax}{\AxisMaxs[\i-1]}%
      \pgfmathsetmacro{\val}{#3[\i-1]}%
      \pgfmathsetmacro{\r}{(\val-\amin)/(\amax-\amin)*\RadarRadius}%
      \xdef\mycoords{\mycoords(\ang:\r)}%
    }%
    \draw[#1,thick,mark=#2,mark options={fill=#1!20}]
      plot coordinates {\mycoords} -- cycle;%
  }

  \begin{tikzpicture}
    \foreach \lvl in {0.25,0.5,0.75,1.0}{%
      \draw[gray!30] (90:{\lvl*\RadarRadius})
        \foreach \i in {2,...,\NumAxes}{%
          -- ({90-(\i-1)*360/\NumAxes}:{\lvl*\RadarRadius})} -- cycle;%
    }
    \foreach \i in {1,...,\NumAxes}{%
      \pgfmathsetmacro{\ang}{90-(\i-1)*360/\NumAxes}%
      \draw[gray!60] (0,0) -- (\ang:\RadarRadius);%
      \pgfmathsetmacro{\lab}{\AxisLabels[\i-1]}%
      \node[font=\small] at (\ang:{\RadarRadius+0.6}) {\lab};%
    }
    \RadarPolygon{okblue}{*}{\ValuesA}
    \RadarPolygon{okorange}{square*}{\ValuesB}
    \RadarPolygon{okgreen}{triangle*}{\ValuesC}
    \RadarPolygon{okvermillion}{diamond*}{\ValuesD}
    \RadarPolygon{okpurple}{star}{\ValuesE}
    
    \begin{scope}[shift={(-1.5,-3.5)},font=\small]
      \draw[okblue,thick]         (0,-0.5) -- (0.8,-0.5) node[right,black]{Obj. 1-3};
      \draw[okorange,thick]       (0,-1.0) -- (0.8,-1.0) node[right,black]{Obj. 1,2,4};
      \draw[okgreen,thick]        (0,-1.5) -- (0.8,-1.5) node[right,black]{Obj. 1-4};
      \draw[okvermillion,thick]   (0,-2.0) -- (0.8,-2.0) node[right,black]{Obj. 1,2,5-7};
      \draw[okpurple,thick]       (0,-2.5) -- (0.8,-2.5) node[right,black]{Obj. 1-7};
    \end{scope}
    \subplotlabel{p3200_radar_plots}{-0.8}{2.1}
  \end{tikzpicture}
  \vspace{-0.5em}
\end{subfigure}\hfill%
\begin{subfigure}[t!]{0.5\textwidth}
  \newcommand{\NumAxes}{7}
  \newcommand{\RadarRadius}{3}
  \def\AxisLabels{{"Obj. 1","Obj. 2","Obj. 3","Obj. 4","Obj. 5","Obj. 6","Obj. 7"}}
  \def\AxisMins{{-0.2,-0.2,-0.2,-0.2,-0.2,-0.2,-0.2}}
  \def\AxisMaxs{{1.0,1.0,1.0,1.0,1.0,1.0,1.0}}
  \def\ValuesA{{0,0,0,1,0.64467567,0.951807229,0.975826972}}
  \def\ValuesB{{0.085365854,0.045745504,0.010622155,0.985785426,0.682311269,1,0.986005089}}
  \def\ValuesC{{0.340650407,0.336467444,0.097116844,0.758982602,0.206553022,0.445783133,0.328244275}}
  \def\ValuesD{{0.499186992,0.492250698,0.100151745,0.667832829,0,0.493975904,0}}
  \def\ValuesE{{0.582926829,0.578466084,0.327769347,0.519131367,0.180208103,0,0.115776081}}
  \def\ValuesF{{0.742276423,0.737742972,0.717754173,0.271432173,0.122647775,0.361445783,0.432569975}}
  \def\ValuesG{{1,1,1,0,1,0.698795181,1}}

  \newcommand{\RadarPolygon}[3]{%
    \gdef\mycoords{}%
    \foreach \i in {1,...,\NumAxes}{%
      \pgfmathsetmacro{\ang}{90-(\i-1)*360/\NumAxes}%
      \pgfmathsetmacro{\amin}{\AxisMins[\i-1]}%
      \pgfmathsetmacro{\amax}{\AxisMaxs[\i-1]}%
      \pgfmathsetmacro{\val}{#3[\i-1]}%
      \pgfmathsetmacro{\r}{(\val-\amin)/(\amax-\amin)*\RadarRadius}%
      \xdef\mycoords{\mycoords(\ang:\r)}%
    }%
    \draw[#1,thick,mark=#2,mark options={fill=#1!20}]
      plot coordinates {\mycoords} -- cycle;%
  }

  \begin{tikzpicture}
    \foreach \lvl in {0.25,0.5,0.75,1.0}{%
      \draw[gray!30] (90:{\lvl*\RadarRadius})
        \foreach \i in {2,...,\NumAxes}{%
          -- ({90-(\i-1)*360/\NumAxes}:{\lvl*\RadarRadius})} -- cycle;%
    }
    \foreach \i in {1,...,\NumAxes}{%
      \pgfmathsetmacro{\ang}{90-(\i-1)*360/\NumAxes}%
      \draw[gray!60] (0,0) -- (\ang:\RadarRadius);%
      \pgfmathsetmacro{\lab}{\AxisLabels[\i-1]}%
      \node[font=\small] at (\ang:{\RadarRadius+0.6}) {\lab};%
    }
    \RadarPolygon{okblue}{*}{\ValuesA}
    \RadarPolygon{okorange}{square*}{\ValuesB}
    \RadarPolygon{okgreen}{triangle*}{\ValuesC}
    \RadarPolygon{okvermillion}{diamond*}{\ValuesD}
    \RadarPolygon{okpurple}{star}{\ValuesE}
    \RadarPolygon{okskyblue}{pentagon*}{\ValuesF}
    \RadarPolygon{okyellow}{otimes*}{\ValuesG}
    
    \begin{scope}[shift={(-2,-3.5)},font=\small]
      \draw[okblue,thick]         (0,-0.5) -- (0.8,-0.5) node[right,black]{1 patient per batch};
      \draw[okorange,thick]       (0,-1.0) -- (0.8,-1.0) node[right,black]{10 patients per batch};
      \draw[okgreen,thick]        (0,-1.5) -- (0.8,-1.5) node[right,black]{100 patients per batch};
      \draw[okvermillion,thick]   (0,-2.0) -- (0.8,-2.0) node[right,black]{200 patients per batch};
      \draw[okpurple,thick]       (0,-2.5) -- (0.8,-2.5) node[right,black]{400 patients per batch};
      \draw[okskyblue,thick]       (0,-3.0) -- (0.8,-3.0) node[right,black]{800 patients per batch};
      \draw[okyellow,thick]       (0,-3.5) -- (0.8,-3.5) node[right,black]{1600 patients per batch};
    \end{scope}
    \subplotlabel{p3200_radar_plots}{-.8}{1.7}
  \end{tikzpicture}
  \vspace{-0.5em}
\end{subfigure}
}
\end{adjustbox}\vspace{-1.3em}%
\caption{Results on all seven objectives on 3200-patients instances. Each axis ranges from the largest shown objective value near the center to the smallest shown objective value at the outer edge of the figure. Because all objectives are minimized, this means that the best achieved objective values correspond to the outermost points in the figure. (a) Scenarios with 400 patients per batch and different sets of minimized objectives. (b) Scenarios minimizing over all seven objectives with different batch sizes.}
\label{fig:p3200_radar_plots}
\end{figure}

\cref{fig:p3200_radar_plots} shows results on all seven objectives together. Overall, we find that using all objectives 1-7 results in equally good or only slightly worse performance on subsets of objectives compared to focusing on those subsets, as shown in \cref{fig:p3200_radar_plots_a}. Note that the scenario with objectives 1-7 only has a relatively poor result on objective 1, where the relative differences among the different scenarios are very small (see \cref{fig:p3200_scheduled_pathways_a}), whereas all other scenarios have relatively poor results on multiple other objectives for which the different scenarios exhibit large relative differences. Furthermore, scheduling with a larger number of patients per batch yields better results, mostly in objectives 1-3, as can be seen in \cref{fig:p3200_radar_plots_b}.



\subsubsection{Varying patient volume and batch size}\label{sec:results_varying_patient_volume_and_batch_size}
\cref{fig:p2600_p3200_p3800_scheduled_pathways,fig:p260_p320_p380_results} show comparisons between results obtained when considering instances of different numbers of patients and scenarios when using objectives 1-7 with different batch sizes. In general, we observe that the different patient volumes show similar behavior with respect to changing the batch size, and that smaller patient volumes lead to better performance in most objectives. For the smaller instances with 260, 320 and 380 patients, the optimal solution could be obtained by scheduling all patients in one batch. Compared to larger batch sizes, we find both a large increase in computation time (\cref{fig:p260_p320_p380_results_a}) and a large improvement in total objective function value (\cref{fig:p260_p320_p380_results_b}).
\begin{figure}[h]
    \centering
\pgfplotsset{
    small,
    xlabel={Number of patients per batch},
    xmode=log,
    grid=major,
    cycle list name=plot_cycle_list,
}
\begin{adjustbox}{center}
\begin{tikzpicture}
    \begin{groupplot}[
        group style={
            group size=3 by 2, 
            horizontal sep=50pt,
            vertical sep=2cm,
        },
        small,
        grid=major,
    ]
        \nextgroupplot[
            title={Computation time per patient},
            xlabel={Number of patients per batch},
            ylabel={Time [s]},
            ymin=0,
            xmode=log,
        ]
            \pgfplotstableread[col sep=semicolon]{data/p2600_p3200_p3800_computation_times_averaged.csv}\mydata
            \addplot table [x=Number of patients per batch p2600, y=p2600] {\mydata};
            \addplot table [x=Number of patients per batch p3200, y=p3200] {\mydata};
            \addplot table [x=Number of patients per batch p3800, y=p3800] {\mydata};
            \subplotlabel{p2600_p3200_p3800_scheduled_pathways}{0.01}{1.04}
        \nextgroupplot[
            title={Scheduled pathways},
            ylabel={(\%)},
            ytick={88,89,90,91,92,93,94,95,96,97,98},
            yticklabels={0,89,90,91,92,93,94,95,96,97,98},
            ymin=88, ymax=98,
            xmode=log,
            legend columns=-1,
            legend entries={{$\lvert\patients\rvert=2600$;},{$\lvert\patients\rvert=3200$;},{$\lvert\patients\rvert=3800$}},
            legend to name=legend_p_2600_p3200_p3800_scheduled_pathways,
        ]
            \pgfplotstableread[col sep=semicolon]{data/p2600_p3200_p3800_scheduled_pathways_fractions_averaged.csv}\mydata
            \addplot table [x=Number of patients per batch p2600, y expr=\thisrow{p2600}*100] {\mydata};
            \addplot table [x=Number of patients per batch p3200, y expr=\thisrow{p3200}*100] {\mydata};
            \addplot table [x=Number of patients per batch p3800, y expr=\thisrow{p3800}*100] {\mydata};
            \subplotlabel{p2600_p3200_p3800_scheduled_pathways}{0.01}{1.04}
        \nextgroupplot[
            title={Scheduled job time},
            ylabel={(\%)},
            ytick={82,84,86,88,90,92,94,96,98},
            yticklabels={0,84,86,88,90,92,94,96,98},
            ymin=82, ymax=98,
            xmode=log,
        ]
            \pgfplotstableread[col sep=semicolon]{data/p2600_p3200_p3800_scheduled_job_time_fractions_averaged.csv}\mydata
            \addplot table [x=Number of patients per batch p2600, y expr=\thisrow{p2600}*100] {\mydata};
            \addplot table [x=Number of patients per batch p3200, y expr=\thisrow{p3200}*100] {\mydata};
            \addplot table [x=Number of patients per batch p3800, y expr=\thisrow{p3800}*100] {\mydata};
            \subplotlabel{p2600_p3200_p3800_scheduled_pathways}{0.01}{1.04}
        \nextgroupplot[
            title={Pathways on one day},
            ylabel={(\%)},
            ytick={71,73,75,77,79,81,83,85},
            yticklabels={0,73,75,77,79,81,83,85},
            ymin=71, ymax=85,
            xmode=log,
        ]
            \pgfplotstableread[col sep=semicolon]{data/p2600_p3200_p3800_all_on_one_day_fractions_averaged.csv}\mydata
            \addplot table [x=Number of patients per batch p2600, y expr=\thisrow{p2600}*100] {\mydata};
            \addplot table [x=Number of patients per batch p3200, y expr=\thisrow{p3200}*100] {\mydata};
            \addplot table [x=Number of patients per batch p3800, y expr=\thisrow{p3800}*100] {\mydata};
            \subplotlabel{p2600_p3200_p3800_scheduled_pathways}{0.01}{1.04}
        \nextgroupplot[
            boxplot,
            boxplot/draw direction=y,
            boxplot/box extend = 0.12,
            title={Patient waiting times},
            xlabel={},
            xtick={1},
            xticklabels={1},
            xmin=4.7, xmax=5.3,
            ylabel={Time [h]},
            ytick={0, 1.25, 3, 5, 7, 9},
            ymin=0,
            grid=major,
            small,
            ymajorgrids,
            xminorgrids=false,
            xmajorgrids=false,
            cycle list name = boxplot_cycle_list,
            unbounded coords=discard,
            extra x ticks={
                1,2,3,4
                },
            extra x tick labels={
                \textcolor{okblue}{8.5}, \textcolor{okblue}{8.8}, \textcolor{okblue}{9.4}, \textcolor{okblue}{9.6} 
            }, 
            extra x tick style={
                tick label style={
                    yshift=1em,       
                    font=\tiny,
                },
                tick style={draw=none},
                grid=none,
            }
        ]
            \pgfplotstableread[col sep=semicolon]{data/waiting_times_between_consultation_and_treatment_on_same_day_combined_over_multiple_instances.csv}\waitingtimesfirst
            \foreach \numberofbatches/\xpos in {
                8/5
            } {
                \foreach \numberofpatients/\columnname/\offset in {
                    {2600}/{obj12345677}/-1,
                    {3200}/{obj12345678}/0,
                    {3800}/{obj123456710}/1
                } {
                    \addplot+[
                        boxplot,
                        boxplot/draw direction=y,
                        boxplot/box extend = 0.12,
                        boxplot/draw position={\xpos + \offset * 0.14},
                    ] table [y={p\numberofpatients\columnname}] {\waitingtimesfirst};
                }
            }
            \subplotlabel{p2600_p3200_p3800_scheduled_pathways}{0.01}{1.04}
        \nextgroupplot[
            title={Function value $\objective_5+\objective_6+\objective_7$},
            xmode=log,
            ylabel={},
            cycle list name=plot_cycle_list,
        ]
        \pgfplotstableread[col sep=semicolon]{data/p2600_p3200_p3800_total_workload_division_penalty.csv}\mydata
        \addplot table [x=Number of patients per batch p2600, y=p2600] {\mydata};
        \addplot table [x=Number of patients per batch p3200, y=p3200] {\mydata};
        \addplot table [x=Number of patients per batch p3800, y=p3800] {\mydata};
        \subplotlabel{p2600_p3200_p3800_scheduled_pathways}{0.01}{1.04}
    \end{groupplot}%
    \coordinate (origin-axis-break) at (group c2r1.south west);
    \draw[white, line width=2.5pt] ($(origin-axis-break)+(-0.15cm, 0.19cm)$) -- ($(origin-axis-break)+(0.15cm, 0.33cm)$);
    \draw[black] ($(origin-axis-break)+(-0.15cm, 0.22cm)$) -- ($(origin-axis-break)+(0.15cm, 0.38cm)$);
    \draw[black] ($(origin-axis-break)+(-0.15cm, 0.12cm)$) -- ($(origin-axis-break)+(0.15cm, 0.28cm)$);
    \coordinate (origin-axis-break) at (group c3r1.south west);
    \draw[white, line width=2.5pt] ($(origin-axis-break)+(-0.15cm, 0.19cm)$) -- ($(origin-axis-break)+(0.15cm, 0.33cm)$);
    \draw[black] ($(origin-axis-break)+(-0.15cm, 0.22cm)$) -- ($(origin-axis-break)+(0.15cm, 0.38cm)$);
    \draw[black] ($(origin-axis-break)+(-0.15cm, 0.12cm)$) -- ($(origin-axis-break)+(0.15cm, 0.28cm)$);
    \coordinate (origin-axis-break) at (group c1r2.south west);
    \draw[white, line width=2.5pt] ($(origin-axis-break)+(-0.15cm, 0.19cm)$) -- ($(origin-axis-break)+(0.15cm, 0.33cm)$);
    \draw[black] ($(origin-axis-break)+(-0.15cm, 0.22cm)$) -- ($(origin-axis-break)+(0.15cm, 0.38cm)$);
    \draw[black] ($(origin-axis-break)+(-0.15cm, 0.12cm)$) -- ($(origin-axis-break)+(0.15cm, 0.28cm)$);
    \node at ($(group c2r2.south)+(0,-1.5cm)$){\pgfplotslegendfromname{legend_p_2600_p3200_p3800_scheduled_pathways}};
\end{tikzpicture}%
\end{adjustbox}
\vspace{-1.6em}
    \caption{(a) Computation times per patient in seconds. (b) Percentages of patient pathways that are scheduled. (c) Percentages of job time that is scheduled. (d) Percentages of patient pathways in $\projects^*$ scheduled on one day, out of the patient pathways in $\projects^*$ that are scheduled. (e) Boxplots of waiting times between consultation and treatment for patient pathways in $\projects^*$ scheduled on the same day. (f) Combined objective function values of workload division objectives, i.e. objectives 5-7.}
    \label{fig:p2600_p3200_p3800_scheduled_pathways}
\end{figure}
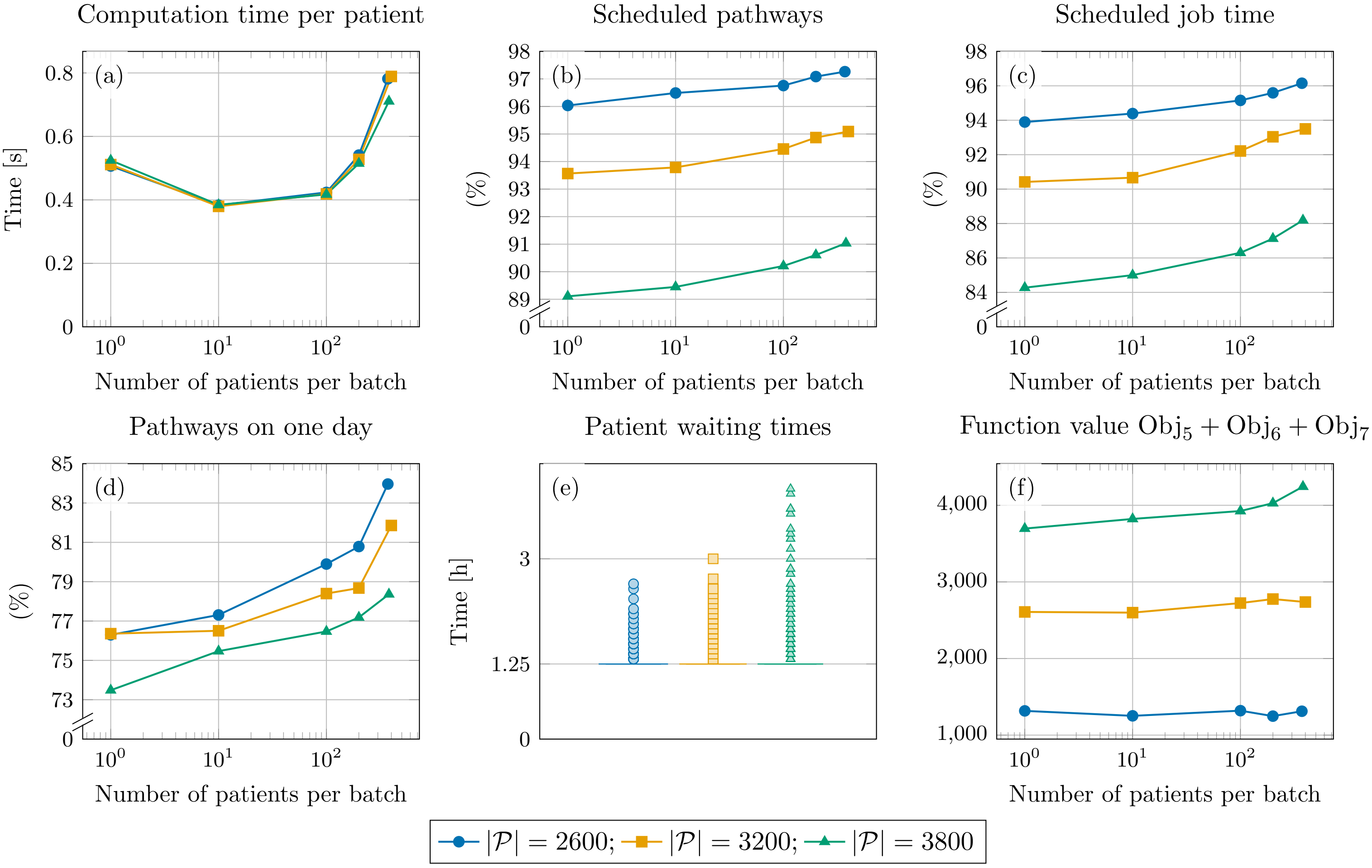
\begin{figure}[h!]
    \centering
    \setcounter{sp}{0}
\pgfplotsset{
    small,
    xlabel={Number of patients per batch},
    xmode=log,
    grid=major,
    cycle list name=plot_cycle_list
}
\begin{tikzpicture}
    \begin{axis}[
        title={Computation time per patient},
        xmode=log,
        ylabel={Time [s]},
        legend columns=-1,
        legend entries={
            {$\lvert \mathcal{P}\rvert = 260$;},
            {$\lvert \mathcal{P}\rvert = 320$;},
            {$\lvert \mathcal{P}\rvert = 380$},
        },
        legend to name=p260_p320_p380_results_legend
    ]
    \pgfplotstableread[col sep=semicolon]{data/p260_p320_p380_computation_times_averaged.csv}\mydata
    \addplot table [x=Number of patients per batch p260, y expr=\thisrow{p260} * 60] {\mydata};
    \addplot table [x=Number of patients per batch p320, y expr=\thisrow{p320} * 60] {\mydata};
    \addplot table [x=Number of patients per batch p380, y expr=\thisrow{p380} * 60] {\mydata};
   
    \subplotlabel{p260_p320_p380_results}{0.01}{1.04}
    \end{axis}
\end{tikzpicture}
\begin{tikzpicture}
    \begin{axis}[
        title={Total objective function value},
        xmode=log,
        ylabel={},
        ymin=0,
        cycle list name=plot_cycle_list
    ]
    \pgfplotstableread[col sep=semicolon]{data/p260_p320_p380_total_penalty.csv}\mydata
    \addplot table [x=Number of patients per batch p260, y=p260] {\mydata};
    \addplot table [x=Number of patients per batch p320, y=p320] {\mydata};
    \addplot table [x=Number of patients per batch p380, y=p380] {\mydata};
    \subplotlabel{p260_p320_p380_results}{0.85}{1.04}
    \end{axis}
\end{tikzpicture}
\\
\ref{p260_p320_p380_results_legend}
\vspace{-0.5em}
    \caption{(a) Computation times per patient in seconds. (b) Total objective function value.}
    \label{fig:p260_p320_p380_results}
\end{figure}
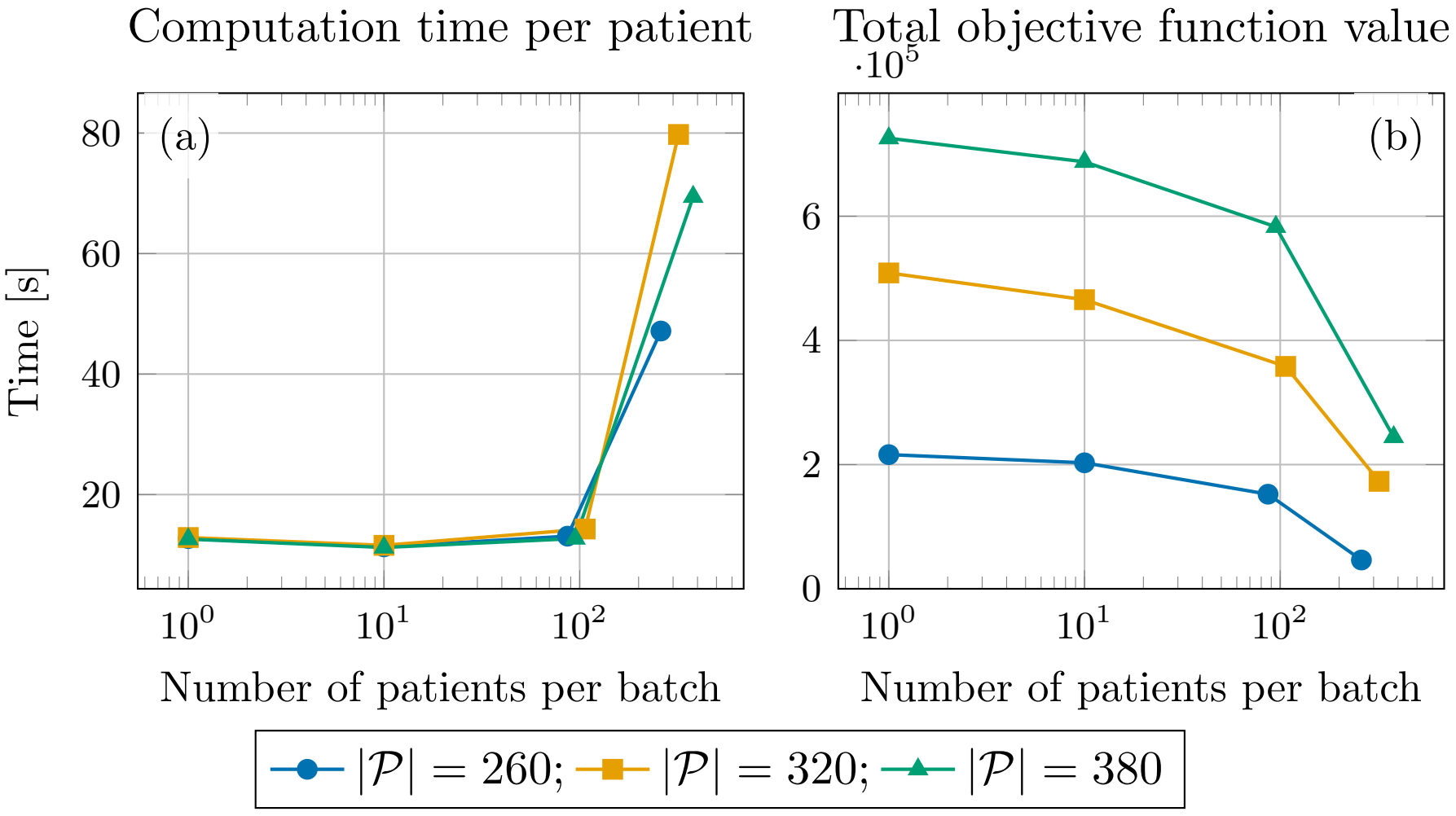




\section{Conclusion}\label{sec:conclusion}
In this study, we develop a general deterministic model for inter- and intraday outpatient systemic therapy scheduling that captures complete and heterogeneous patient pathways, allowing multiple treatment cycles per patient. The objectives of the model are to schedule as many as possible ordered appointments and to minimize the number of hospital visits, patient waiting times and staff workload imbalances. We introduce a batch scheduling approach to evaluate different workflow integration possibilities. The model and solution method are tested using numerical experiments based on historical data from a Dutch Academic Medical Center. The results indicate that good schedules can be obtained with respect to all objectives, and that scheduling patients in larger batches simultaneously leads to schedules of higher quality. These results, combined with the aim in clinical practice that patients are informed about their appointments well in advance, could motivate a phased workflow where, for example, ordered patient appointments are collected until a cutoff point several weeks before their aimed appointment date, that all these collected patients are scheduled in one batch, and that patients whose appointment orders come in after the cutoff point are scheduled in smaller batches on a daily basis or in an ad hoc manner.

We identify several directions for future research. First, in this work, a deterministic problem was formulated, to test the potential of creating schedules in an automated way using the determined objectives. A next step is to evaluate the effect of including uncertainty to the problem on the quality of the obtained solutions, enabling the need for heuristics to deal with the computational complexity of the resulting problem. 

Second, the optimization problem we consider is a dynamic problem, where scheduling decisions have to be made now, without knowing what jobs will arrive in the future. The method we present does not account for this yet. It would be of great interest to study the potential of applying new and existing methods for dynamic scheduling to this problem.

Furthermore, we studied the effect of scheduling patients in batches of different sizes, which is an important aspect of a potential workflow for planners with an automated scheduling tool. In this work, we assumed that appointments scheduled in one batch cannot be altered when scheduling a subsequent batch. However, in practice there might be room for (small) modifications to previously scheduled appointments. This would increase the flexibility in scheduling later batches, potentially leading to improved schedules, perhaps at the cost of increased computation times. It is an interesting future research direction to study the effect of allowing such modifications on the final schedule quality.

The current tradeoff between minimizing the number of hospital visits and minimizing patient waiting times exists mostly because of the time required for treatment preparation at the pharmacy between consultation and treatment. Treatment is prepared only after consultation to reduce spillage (both in terms of money in case of expensive medications, and in terms of materials) of medication in case the treatment is canceled. However, a significant portion of treatments is cheap and/or could potentially be reused for other patients, as shown by \textcite{masselink_preparation_2012}. It would be interesting to see if allowing pre-preparation of (some) treatments could reduce waiting times and/or the number of hospital visits.

An important step towards more balanced schedules for the day treatment center is to determine the acuity of different treatments, i.e., how labor-intensive the treatments are. Subsequently, an acuity-based objective (or acuity-based constraints) could be incorporated into the model and scheduling methods, potentially leading to more robust schedules and increased job satisfaction for nurses.

To test the potential real-world impact of these methods, clinical pilots will have to be performed, comparing manual and automated scheduling.

Finally, it is interesting to assess the potential of these methods when applied to other hospitals and/or departments.

\section{CRediT author statement}\label{sec:CRediT}
\textbf{J.C.A. Faasse:} Methodology, Software, Writing – original draft, Writing – review \& editing. \textbf{J.T. van Essen:} Methodology, Funding acquisition, Supervision, Writing – review \& editing. \textbf{U.J. Corredoira:} Data Curation, Investigation. \textbf{P. Veenstra:} Conceptualization, Validation. \textbf{M. Mulder:} Funding acquisition, Supervision, Writing – review \& editing. \textbf{S.F. Petit:} Funding acquisition, Supervision, Writing – review \& editing.

\section{Acknowledgments}\label{sec:acknowledgments}
This research is funded by KWF Dutch Cancer Society (project number 2024-2 DEV / 16128) and is a collaboration between Delft University of Technology and the Erasmus Medical Center Rotterdam, both located in The Netherlands.

\section{Declaration of generative AI and AI-assisted technologies in the manuscript preparation process.}
During the preparation of this work, the authors used generative AI (Claude, GitHub Copilot, Mistral and GreenPT) to help with creating formats for (LaTeX) figures and as a coding assistant. After using the AI tools, the authors reviewed and edited the content as needed and take full responsibility for the content of the published paper.

\printbibliography

\clearpage
\setcounter{section}{0}
\renewcommand{\thesection}{S\arabic{section}}
\counterwithin{table}{section}
\counterwithin{equation}{section}

\section{Mixed-Integer Linear Program}\label{sec:appendix_MILP}
\begin{center}
\begin{longtable}{lp{14cm}}
    \caption{Notation used in the Mixed-Integer Linear Program} \label{tab:MILP-Notation} \\
    \toprule
    Notation & Meaning \\
    \midrule
    \endfirsthead
    \multicolumn{2}{l}{\emph{Continued from the previous page}} \\
    \midrule
    Notation & Meaning \\
    \midrule
    \endhead
    \midrule
    \multicolumn{2}{r}{\emph{Continues on the next page}}
    \endfoot
    \bottomrule
    \endlastfoot
    \multicolumn{2}{l}{\emph{Sets and indices}} \\
    \midrule
    $\bedblocks$  & Set of bed blocks ($b \in \bedblocks \subseteq \blocks$) \\
    $\chairblocks$  & Set of chair blocks ($b \in \chairblocks \subseteq \blocks$) \\
    $\days$           & Set of all days in the planning period ($d \in \days)$ \\
    $\treatmentPlaces$ & Set of treatment places ($f \in \treatmentPlaces \subseteq \resources$) \\
    $\treatmentPlaces_j$ & Set of allowed treatment places for job $j \in \dayTreatmentCenterJobs$ ($f \in \treatmentPlaces_j \subseteq \treatmentPlaces$) \\
    $\blocks$           & Set of treatment blocks at the day treatment center ($b \in \blocks \subseteq \resources$) \\
    $\jobs$           & Set of jobs ($j \in \jobs$) \\
    $\jobs_p$         & Set of jobs of patient $p \in \patients$ ($j \in \jobs_p \subseteq \jobs$) \\
    $\jobs_q$         & Set of jobs in project $q \in \projects$ ($j \in \jobs_q \subseteq \jobs$) \\
    $\physicalJobs_q$ & Set of jobs in project $q \in \projects$ requiring patient's physical presence ($j \in \physicalJobs_q \subseteq \jobs_q$)\\
    $\resourceJobs$ & Set of jobs that require resource $r \in \resources$ ($j \in \resourceJobs \subseteq \jobs$)\\ 
    $\dayTreatmentCenterJobs$    & Set of day treatment center jobs ($j \in \dayTreatmentCenterJobs \subseteq \jobs$)\\
    $\outpatientClinicJobs$   & Set of consultation jobs ($j \in \outpatientClinicJobs \subseteq \jobs$) \\
    $\maxInterjobDays$ & Set of job pairs ($\{i,j\} \in \maxInterjobDays \subset \jobs \times \jobs$) with a maximum number of days in between \\ 
    $\minInterjobDays$ & Set of job pairs ($\{i,j\} \in \minInterjobDays \subset \jobs \times \jobs$) with a minimum number of days in between \\
    $\outpatientClinicians$  & Set outpatient clinicians (doctors and nurse practitioners, $o \in \outpatientClinicians \subseteq \resources$) \\
    $\outpatientClinicians_j$    & Set of allowed outpatient clinicians for job $j \in \outpatientClinicJobs$ ($o \in \outpatientClinicians_j \subseteq \outpatientClinicians$) \\ 
    $\patients$           & Set of patients ($p \in \patients$)  \\
    $\mathcal{PREC}$         & Set of precedence constraints ($\{i,j\} \in \mathcal{PREC} \subset \jobs \times \jobs$) with job $i \in \jobs$ preceding job $j \in \jobs$ \\
    $\projects$           & Set of projects, i.e. patient pathways ($q \in \projects$) \\
    $\possibleWaitingProjects$   & Set of projects with possible waiting time ($q \in \possibleWaitingProjects = \{q \in \projects: |\physicalJobs_q| \geq 2\}$) \\
    $\projects_p$         & Set of projects of patient $p \in \patients$ ($q \in \projects_p \subseteq \projects$) \\
    $\resources$           & Set of resources ($r \in \resources$)\\
    $\timeSlots$ & Set of all time slots ($t \in \timeSlots$) \\
    $\timeSlotsOnDay$           & Set of all time slots on day $d \in \days$ ($t \in \timeSlotsOnDay \subseteq \timeSlots$) \\
    \midrule
    \multicolumn{2}{l}{\emph{Parameters}}   \\
    \midrule
    $c_{rdt}$       & Capacity of resource $r \in \resources$ on day $d \in \days$ at time slot $t \in \timeSlotsOnDay$ \\
    $d_j^-$           & Earliest day on which job $j \in \jobs$ can be scheduled \\
    $d_j^+$           & Latest day on which job $j \in \jobs$ can be scheduled \\
    $g_{rj}$       & Usage of resource $r \in \resources$ by job $j \in \jobs$ \\
    $\bigMdays$             & Difference between first and last day in planning horizon: $\bigMdays = \max_{d \in \days} d - \min_{d \in \days}d$ \\
    $\bigMtime$ & Number of time slots in longest day in planning horizon: $\bigMtime = \max_{d \in \days} (\max_{t \in \timeSlots_d} t - \min_{t \in \timeSlots_d} t)$ \\
    $s_j$           & Duration of job $j$ \\
    $t_j^-$           & Earliest time slot at which job $j \in \jobs$ can be scheduled \\
    $t_j^+$           & Latest time slot at which job $j \in \jobs$ can be scheduled \\
    $w_i$               & Weight of objective $i$ \\
    $\Delta d_{ij}^-$            & Minimal difference in days between job $i \in \jobs$ and job $j \in \jobs$ \\
    $\Delta d_{ij}^+$            & Minimal difference in days between job $i \in \jobs$ and job $j \in \jobs$ \\
    $\mu_{bdt}$ & Relative desirability of workload at treatment block $b \in \blocks$, day $d \in \days$ and time slot $t \in \timeSlotsOnDay$ \\
    $\lambda_d$ & Total treatment place capacity on day $d \in \days$: $\lambda_d = \sum_{f \in \treatmentPlaces}\sum_{t \in \timeSlotsOnDay} c_{fdt}$ \\
    \midrule
    \multicolumn{2}{l}{\emph{Decision variables}} \\
    \midrule
    $x_{jdt}$             & $\begin{cases}
        1, & \quad \text{job } j \in \jobs \text{ starts on day } d \in \days \text{ at time slot } t \in \timeSlotsOnDay \\
        0, & \quad \text{otherwise}
    \end{cases}$ \\
    $y_{jdto}$ & $\begin{cases}
        1, & \quad \text{job } j \in \outpatientClinicJobs \text{ starts on day } d \in \days \text{ at time slot } t \in \timeSlotsOnDay \\ & \quad \text{with outpatient clinician } o \in \outpatientClinicians \\
        0, & \quad \text{otherwise}
    \end{cases}$ \\
    $y_{jdtf}$ & $\begin{cases}
        1, & \quad \text{job } j \in \dayTreatmentCenterJobs \text{ starts on day } d \in \days \text{ at time slot } t \in \timeSlotsOnDay \\ & \quad \text{ on treatment place } f \in \treatmentPlaces \\
        0, & \quad \text{otherwise}
    \end{cases}$ \\
    \midrule
    \multicolumn{2}{l}{\emph{Auxiliary variables}} \\
    \midrule
    $z_{q}$         & $\begin{cases}
        1, & \quad \text{all jobs in patient pathway } q \in \projects \text{ are scheduled at any day and time} \\
        0, & \quad \text{otherwise (i.e. all jobs in patient pathway } q \text{ are not scheduled at all)}
    \end{cases}$ \\
    $\delta_j$                 & Day on which job $j \in \jobs$ is scheduled \\
    $\tau_{j}$       & Scheduled start time of job $j \in \jobs$ \\
    $\alpha_q$          & Maximum difference in days among jobs $j \in \physicalJobs_q$ of project $q \in \projects$ \\
    $\gamma_{qd}^-$        & Earliest start time of a physical job $j \in \physicalJobs_q$ of project $q \in \projects$ on day $d \in \days$ \\
    $\gamma_{qd}^+$         & Latest end time of a physical job $j \in \physicalJobs_q$ of project $q \in \projects$ on day $d \in \days$ \\
    $\beta_{qd}$       & Total waiting time between physical jobs of project $q \in \projects$ on day $d \in \days$ \\
    $\zeta_{bdt}$       & Use of block $b \in \blocks$ on day $d \in \days$ at time slot $t \in \timeSlotsOnDay$, above half of capacity $c_{bdt}$ \\
    $\epsilon_d^{\mathrm{chairs}}$  & Maximum number of treatments scheduled at any chair block $b \in \chairblocks$ on day $d \in \days$ \\
    $\epsilon_d^{\mathrm{beds}}$  & Maximum number of treatments scheduled at any bed block $b \in \bedblocks$ on day $d \in \days$ \\
    $\eta$ & Maximum relative total workload on any day $d \in \days$
\end{longtable}
\end{center}

\noindent The MILP, as given in \cref{sec:MILP}, using notation shown in \cref{tab:MILP-Notation}, is shown in full here:
\begin{align}
    \min & \quad w_1\sum_{q \in \projects} (1-z_q) + w_2 \sum_{j \in \jobs}(1-z_{q_j}) + w_3\sum_{q \in \projects} \alpha_q + w_4\sum_{q \in \projects} \sum_{d \in \days} \beta_{qd} \nonumber \\
    & \quad + w_5\sum_{b \in \blocks} \sum_{d \in \days} \sum_{t \in \timeSlotsOnDay} \zeta_{bdt} + w_6 \sum_{d \in \days} \left( \epsilon_d^{\mathrm{chairs}} + \epsilon_d^{\mathrm{beds}} \right) + w_7 \eta;
\end{align}
subject to:
\begin{align}
    & \sum_{d \in \days} \sum_{t \in \timeSlotsOnDay} x_{jdt} = z_{q_j}, &&\quad \forall j \in \jobs, \\
    & z_{q_i} = z_{q_j}, &&\quad \forall q \in \projects, i,j \in \jobs_q, \\
     & \sum_{d \in \days} \sum_{t \in \timeSlotsOnDay} x_{jdt} d = \delta_j, && \quad \forall j \in \jobs, \\
    & \sum_{d \in \days} \sum_{t \in \timeSlotsOnDay} x_{jdt} t = \tau_j, && \quad \forall j \in \jobs, \\
    & d_j^- - \bigMdays(1-z_{q_j}) \leq \delta_j \leq d_j^+ + \bigMdays(1-z_{q_j}), && \quad \forall j \in \jobs, \\
    & t_j^- - \bigMtime(1-z_{q_j}) \leq \tau_j \leq t_j^+ + \bigMtime(1-z_{q_j}), && \quad \forall j \in \jobs, \\
    & \delta_{i} \leq \delta_j + \bigMdays(2-z_{q_i}-z_{q_j}), && \quad \forall \{i,j\} \in \precedenceRelations, \\
    & \tau_{i} + s_{i} \leq \tau_j + \bigMtime(\delta_j - \delta_{i}) + \bigMtime(2-z_{q_i}-z_{q_j}), && \quad \forall \{i,j\} \in \precedenceRelations, 
\end{align}
\begin{align}
    & \delta_j - \delta_i \geq \Delta d_{ij}^- - \bigMdays(2-z_{q_i}-z_{q_j}), && \quad \forall \{i,j\} \in \minInterjobDays, \\
    & \delta_j - \delta_i \leq \Delta d_{ij}^+ + \bigMdays(2-z_{q_i}-z_{q_j}), && \quad \forall \{i,j\} \in \maxInterjobDays, \\
    & z_{q_j} \leq z_{q_i}, && \quad \forall \{i,j\} \in \minInterjobDays \cup \maxInterjobDays: q_i \neq q_j, \\
    & \sum_{j \in \resourceJobs} \sum_{t' = 1}^{s_j} x_{jd(t - t' + 1)} g_{rj} \leq c_{rdt}, && \quad \forall r \in \resources, d \in \days, t \in \timeSlotsOnDay, \\
    & \sum_{o \in \outpatientClinicians_j} y_{jdto} = x_{jdt}, && \quad \forall j \in \outpatientClinicJobs, d \in \days, t \in \timeSlotsOnDay, \\
    & \sum_{j \in \outpatientClinicJobs} \sum_{t' = 1}^{s_j} y_{jd(t - t' + 1)o} \leq c_{odt}, && \quad \forall d \in \days, t \in \timeSlotsOnDay, o \in \outpatientClinicians, \\
    & \sum_{f \in \treatmentPlaces_j} y_{jdtf} = x_{jdt}, && \quad \forall j \in \dayTreatmentCenterJobs, d \in \days, t \in \timeSlotsOnDay \\
    & \sum_{f \in b}\sum_{j \in \dayTreatmentCenterJobs: f \in \treatmentPlaces_j} y_{jdtf} \leq 1, && \quad \forall d \in \days, t \in \timeSlotsOnDay, b \in \blocks, \\
    & \sum_{j \in \dayTreatmentCenterJobs: f \in \treatmentPlaces_j} \sum_{t' = 1}^{s_j} y_{jd(t - t' + 1)f} \leq c_{fdt}, && \quad \forall d \in \days, t \in \timeSlotsOnDay, f \in \treatmentPlaces,
\end{align}
\begin{align}
    &\alpha_q \geq \delta_j - \delta_i, && \quad \forall q \in \projects, i,j \in \physicalJobs_q: i \neq j, \\
    & \gamma_{qd}^- \leq \tau_j + \bigMtime \left(1 - \sum_{t \in \timeSlotsOnDay} x_{jdt} \right), && \quad \forall q \in \projects, d \in \days, j \in \physicalJobs_q, \\ 
    & \gamma_{qd}^+ \geq \tau_j + s_j - \bigMtime \left(1 - \sum_{t \in \timeSlotsOnDay} x_{jdt} \right), && \quad \forall q \in \projects, d \in \days, j \in \physicalJobs_q, \\
    & \beta_{qd} \geq \gamma_{qd}^+ - \gamma_{qd}^- - \sum_{j \in \physicalJobs_q} \sum_{t \in \timeSlotsOnDay} x_{jdt} s_j, && \quad \forall q \in \projects, d \in \days,
\end{align}
\begin{align}
    & \zeta_{bdt} \geq \left( \sum_{f \in b} \sum_{j \in \dayTreatmentCenterJobs: f \in \treatmentPlaces_j} \sum_{t'=1}^{s_j} y_{jd(t-t'+1)f} \right) - \mu_{bdt} \frac{c_{bdt}}{2}, && \quad \forall d \in \days, t \in \timeSlotsOnDay, b \in \blocks, \\
    & \epsilon_d^{\mathrm{chairs}} \geq \sum_{f \in b} \sum_{j \in \dayTreatmentCenterJobs: f \in \treatmentPlaces_j} \sum_{t \in \timeSlotsOnDay} y_{jdtf}, && \quad \forall d \in \days, b \in \chairblocks, \\
    & \epsilon_d^{\mathrm{beds}} \geq \sum_{f \in b} \sum_{j \in \dayTreatmentCenterJobs: f \in \treatmentPlaces_j} \sum_{t \in \timeSlotsOnDay} y_{jdtf}, && \quad \forall d \in \days, b \in \bedblocks, \\
     & \eta \geq \frac{1}{\lambda_d}\sum_{j \in \dayTreatmentCenterJobs} \sum_{t \in \timeSlotsOnDay} x_{jdt} s_j, && \quad \forall d \in \days,
\end{align}
\begin{align}
     & x_{jdt} \in \{0,1\}, && \quad \forall j \in \jobs, d \in \days, t \in \timeSlotsOnDay, \\
     & z_q \in \{0,1\}, && \quad \forall q \in \projects, \\
     & \delta_j, \tau_j \geq 0, && \quad \forall j \in \jobs, \\
     & y_{jdto} \in \{0,1\}, && \quad \forall j \in \outpatientClinicJobs, d \in \days, t \in \timeSlotsOnDay, o \in \outpatientClinicians_j \\
     & y_{jdtf} \in \{0,1\}, && \quad \forall j \in \dayTreatmentCenterJobs, d \in \days, t \in \timeSlotsOnDay, f \in \treatmentPlaces_j, \\
     & \alpha_q \geq 0, && \quad \forall q \in \projects, \\
     & \gamma^-_{qd}, \gamma^+_{qd}, \beta_{qd} \geq 0, && \quad \forall q \in \projects, d \in \days, \\
     & \zeta_{bdt} \geq 0, && \quad \forall b \in \blocks, d \in \days, t \in \timeSlotsOnDay, \\
     & \epsilon_d^{\mathrm{chairs}}, \epsilon_d^{\mathrm{beds}} \geq 0, && \quad \forall d \in \days, \\
     & \eta \geq 0.
\end{align}

\newgeometry{bottom=2.5cm, top=1.5cm, left=1.5cm, right=1.5cm}
\section{Treatment types}\label{sec:appendix_treatment_types}
\begin{center}
\begin{longtable}{c|p{6cm}|c|S[table-format=1.2e-1,
          round-precision=3,
          round-mode=figures, 
          exponent-mode=scientific]|S[table-format = 3]|S[table-format = 3]}
    \caption{Treatment types used in test instance generation} \label{tab:treatment_types} \\
    \toprule
    \multicolumn{1}{p{1.1cm}|}{\makecell[c]{Index\\\textcolor{white}{(minut}}} & \multicolumn{1}{p{1.5cm}|}{\makecell[c]{Description (in Dutch)\\\textcolor{white}{description}}}                               & \multicolumn{1}{p{1.6cm}|}{\makecell[c]{Duration\\(minutes)}} & \multicolumn{1}{p{2.3cm}|}{\makecell[c]{Relative\\frequency (\%)}} & \multicolumn{1}{p{2.3cm}|}{\makecell[c]{Relative chair\\frequency (\%)}} & \multicolumn{1}{p{2.3cm}}{\makecell[c]{Relative bed\\frequency (\%)}} \\
    \midrule
    \endfirsthead
    \multicolumn{6}{l}{\emph{Continued from the previous page}} \\
    \midrule
    \multicolumn{1}{p{1.1cm}|}{\makecell[c]{Index\\\textcolor{white}{(minut}}} & \multicolumn{1}{p{1.5cm}|}{\makecell[c]{Description\\\textcolor{white}{description}}}                               & \multicolumn{1}{p{1.6cm}|}{\makecell[c]{Duration\\(minutes)}} & \multicolumn{1}{p{2.3cm}|}{\makecell[c]{Relative\\frequency (\%)}} & \multicolumn{1}{p{2.3cm}|}{\makecell[c]{Relative chair\\frequency (\%)}} & \multicolumn{1}{p{2.3cm}}{\makecell[c]{Relative bed\\frequency (\%)}} \\
    \midrule
    \endhead
    \midrule
    \multicolumn{6}{r}{\emph{Continues on the next page}}
    \endfoot
    \bottomrule
    \endlastfoot
1              & Cemiplimab                                         & 60                          & 1.047511042               & 94                              & 6                             \\
2              & Doxorubicine / Trabectidine                         & 240                         & 0.005968724               & 17                              & 83                            \\
3              & 1e Rituximab / Gemcitabine / Oxaliplatin              & 510                         & 0.001989575               & 0                               & 100                           \\
4              & 1e Ruximab / Gemcitabine / Oxaliplatine                & 510                         & 0.001989575               & 0                               & 100                           \\
5              & ABVD                                               & 165                         & 0.098483944               & 39                              & 61                            \\
6              & AC met hoofdhuidkoeling                            & 135                         & 0.004973937               & 0                               & 100                           \\
7              & AC-3 wekelijks gemetastaseerd                      & 75                          & 0.041781067               & 86                              & 14                            \\
8              & AC-3 wekelijks niet gemetastaseerd                 & 75                          & 0.576976642               & 88                              & 12                            \\
\end{longtable}
\end{center}
\restoregeometry

\end{document}